\documentclass{amsart}

\usepackage{amsmath,amssymb,amsthm}
\usepackage{graphicx,enumitem,microtype,needspace,bm}
\usepackage{array,booktabs,longtable,comment}
\usepackage{algorithm,algorithmic}
\usepackage[hidelinks]{hyperref}

\newtheorem{theorem}{Theorem}[section]
\newtheorem{definition}[theorem]{Definition}
\newtheorem{proposition}[theorem]{Proposition}

\newtheorem{lemma}[theorem]{Lemma}
\numberwithin{equation}{section}

\newcommand{\wh}{\widehat}

\newcommand{\F}{\mathbb F}

\newcommand{\HFK}{\widehat{HFK}}

\title{Diagonal knots and positive braids}
\author{Zhechi Cheng}
\address{School of Mathematics and Statistics, Wuhan University, Wuhan, Hubei, 430072, China}
\email{\href{mailto:zcheng@whu.edu.cn}{zcheng@whu.edu.cn}}
\author{Hajime Kubota}
\address{School of Interdisciplinary Mathematical Sciences, Meiji University, 4-21-1, Nakano, Nakano-ku, Tokyo 164-8525, Japan}
\email{\href{mailto:kubota_hajime@meiji.ac.jp}{kubota\_hajime@meiji.ac.jp}}

\begin{document}

\begin{abstract}
We show that the set of positive braid knots is the same as the set of diagonal knots when the braid index is at most $3$. We also show that neither of these sets contains the other for higher strands. 
\end{abstract}

\maketitle
\setcounter{tocdepth}{1}
\tableofcontents

\section{Introduction}
\emph{Diagonal knots} and \emph{positive braid knots} are defined by two different diagrammatic descriptions of knots. Diagonal knots use grid diagrams that are $n\times n$ squares, some of which are decorated with an $O$ or $X$ so that each row and column contain exactly one $O$ and $X$. A \emph{diagonal knot} admits a grid diagram whose $O$-markings lie on the main diagonal, while a \emph{positive braid knot} is the closure of a braid with only positive Artin generators. Both classes are subsets of fibered \cite{Stallings,Razumovskii2014,Kubota25} positive knots, and they share the same Floer-theoretic properties developed independently by both authors \cite{Kubota25,CH}. Vance asked whether the two classes of knots coincide \cite[Question 1.3]{Kubota25}. We first give an affirmative answer for Vance's question up to braid index $3$.

\begin{theorem}\label{thm:3b}
    Let L be a link of braid index at most $3$. The link $L$ is a positive braid link if and only if $L$ can be presented by a diagonal diagram. 
\end{theorem}
\noindent Theorem \ref{thm:3b} works for links. The discussion of links is confined to Section \ref{sec:2}. 

For knots with braid index larger than $3$, the first author and Hedden showed that the knot $14n_{5644}$ is diagonal but not a positive braid closure \cite[Proposition 1.4]{CH}. This refutes one side of the implication for larger braid indices. We now give a counterexample to the converse. 

\begin{theorem}\label{thm:13n5016}
    The positive braid knot $13n_{5016}$ is not a diagonal knot. 
\end{theorem}

We prove Theorem \ref{thm:13n5016} by showing that any prime diagonal knot of genus $5$ or less must be one of the knots in Appendix \ref{app:A}. The knot $13n_{5016}$ is the closure of the positive $4$-braid $\sigma_1\sigma_2^2\sigma_1\sigma_3\sigma_2^2\sigma_1\sigma_3\sigma_2^3\sigma_3$ \cite{positive-braid-knot-list}. So by Theorem \ref{thm:3b}, its braid index is exactly $4$ and the bound in Theorem \ref{thm:3b} is optimal. The proof is done by a classification of genus $5$ diagonal knots. In the other direction, the previous example $14n_{5644}$ belongs to an infinite family of diagonal knots $D_n$ that are not positive braids.

\begin{theorem}\label{thm:dn}
    Let $D_n$ be the boundary knot of the arborescent positive Hopf plumbing along a star-shaped graph of degree $n\ge5$ with arm lengths $(1,2,\ldots,2)$. The knot $D_n$ is diagonal but cannot be realized as a positive braid closure.
\end{theorem}

\noindent The knot $D_5$ is exactly $14n_{5644}$ in \cite[Proposition 1.4]{CH}. Our proof uses Ito's polynomial bounds for positive braids \cite{Ito22}.

\subsection*{Acknowledgement} The authors thank Tetsuya Ito and Robert Lipshitz for helpful discussions. ZC was supported by NSFC grant No.~12401087. 

The authors used OpenAI's ChatGPT for making the code of checking grid diagrams, making figures, and fixing English grammar. The authors take full responsibility for the manuscript and the code.


\section{Links with braid index at most 3}\label{sec:2}
In this section, we discuss links, and \emph{diagonal links} refer to links with diagonal diagrams. Among links of braid index at most $2$, both diagonal links and positive braids consist of the torus link $T(2,n)$ with $n\ge0$. Thus, we focus our attention on $3$-braids. 
We break the proof into two subsections by showing that one contains the other. 

We note that there is a difference between a positive $n$-braid and a positive braid of braid index $n$, because a positive link may not have a positive representation with minimal strands \cite[Example 7]{Stoimenow02}. 
However, Stoimenow proved that every positive braid link of braid index $3$ is the closure of a positive $3$-braid \cite[Theorem 1.3]{Stoimenow3Braids17}, so in this section we treat these two notations as equal. We use $x_i$ for the Artin generators, we abbreviate them as $a$, $b$, $c$, and $d$, respectively, whenever defined. 

\subsection{Positive $3$-braids are diagonal}
We assume both words $a=x_1$ and $b=x_2$ occur in our positive $3$-braid $\beta$, otherwise it is the torus link split union with an unknot $T(2,n)\sqcup U$, which is obviously diagonal. After a cyclic permutation, we assume that our positive braid knot has the form 
\[\beta=a^{p_1}b^{q_1}\cdots a^{p_r}b^{q_r}, \qquad r,p_i,q_i\ge1\]. 
\begin{proposition}\label{prop:3pequiv}
    A positive $3$-braid $\beta=a^{p_1}b^{q_1}\cdots a^{p_r}b^{q_r}$ is equivalent to $T_rH_rM_r$ using braid relations and stabilizations. For $r=1$, set $H_1=M_1=1$ and $T_1=a^{p_1}b^{q_1}$. For $r\geq2$, the three factors are defined as follows.
\begin{itemize}
    \item $H_r$ is the head $(\prod_{i=1}^{r-2}x_i^{p_{i+1}-1})x_{r-1}^{p_r}x_r^{q_r}$.
    \item $M_r$ is the middle part $M_r=E_{r-2}E_{r-3}\cdots E_1$, with $E_i=x_ix_{i+1}x_{i+2}$. 
    \item $T_r$ is the tail $x_1^{p_1}x_2^{q_1}(\prod_{i=3}^{r}x_i^{q_{i-1}-1})$.
\end{itemize}
\begin{proof}
    We induct on $r$. For $r=1$, the assertion holds by definition. For $r=2$, we have $M_2=1$ and $T_2H_2=\beta$. Suppose the assertion holds for $r\geq 2$, a braid $\beta=a^{p_1}b^{q_1}\cdots a^{p_{r+1}}b^{q_{r+1}}$ can be arranged as $T_rH_rM_ra^{u}b^{v}$ with $u=p_{r+1}$ and $v=q_{r+1}$, using inductive hypothesis. The braid relations give 
    \begin{equation}
        \label{eq:ej}
   E_jx_j=x_{j+1}E_j,\qquad E_jx_{j+1}=x_{j+2}E_j . \end{equation} 
    Thus $M_r a^u b^v=x_{r-1}^u x_r^vM_r$. This moves the additional terms ahead of $M_r$ and we get $T_rH_rx_{r-1}^u x_r^vM_r$. 
    The part $H_r$ in front of the additional terms ends in $x_{r-1}^{p_r}x_r^{q_r}$, so we have
    \begin{equation}\label{eq:mid}H_rx_{r-1}^u x_r^v=(\prod_{i=1}^{r-2}x_i^{p_{i+1}-1})x_{r-1}^{p_r}x_r^{q_r}x_{r-1}^ux_r^v.\end{equation}
    Now we positively stabilize after the first $x_r$ with a new generator $x_{r+1}$, and the braid relations give 
    \begin{align*}
    x_{r-1}^{p_r}x_rx_{r+1}x_r^{q_r-1}x_{r-1}^ux_r^v &=x_{r-1}^{p_r}x_{r+1}^{q_r-1}x_rx_{r+1}x_{r-1}^ux_r^v\\
    &=x_{r+1}^{q_r-1}x_{r-1}^{p_r-1}(x_{r-1}x_rx_{r+1})x_{r-1}^ux_r^v \\
    &=x_{r+1}^{q_r-1}x_{r-1}^{p_r-1}x_{r}^ux_{r+1}^v(x_{r-1}x_rx_{r+1})
    \end{align*}
    where the last step uses Equation~\ref{eq:ej}. Since the rest of the terms in $H_r$ are $x_i$ with $i\le r-2$, $x_{r+1}$ commutes
    with all of them. Moving the $x_{r+1}^{q_r-1}$ to the left of $H_r$ and combining it with $T_r$ gives $T_{r+1}$. The term $x_{r-1}^{p_r-1}x_{r}^ux_{r+1}^v$ extends the remaining part of $H_r$ to $H_{r+1}$. The last term $(x_{r-1}x_rx_{r+1})$ extends $M_r$ to $M_{r+1}$. 
\end{proof}

\end{proposition}

We rearrange the order of $3$ parts in Proposition~\ref{prop:3pequiv} as $H_rM_rT_r$ by a cyclic permutation, which gives the same braid closures. From now on, we suppress the subscript $r$.

\begin{proposition}\label{prop:3pdiagonal}
    A positive braid represented by $HMT$ in Proposition~\ref{prop:3pequiv} is diagonal. 
\end{proposition}

\begin{proof} There is a natural way to read positive braid representations from certain diagonal diagrams. We apply the Seifert algorithm to the diagram. If the Seifert circles form a single nested chain $C_1,\ldots,C_s$, numbered from outside to inside, then the diagram represents a positive braid closure with the $C_i$ as the $i$-th strand of the braid, and the crossings connecting adjacent circles as the braid elements. For example, the grid diagram in Figure~\ref{fig:combined} can be thought of as a positive braid, but the diagram in Figure~\ref{fig:dn} is not. 

\begin{figure}
    \centering
    \includegraphics[width=1\linewidth]{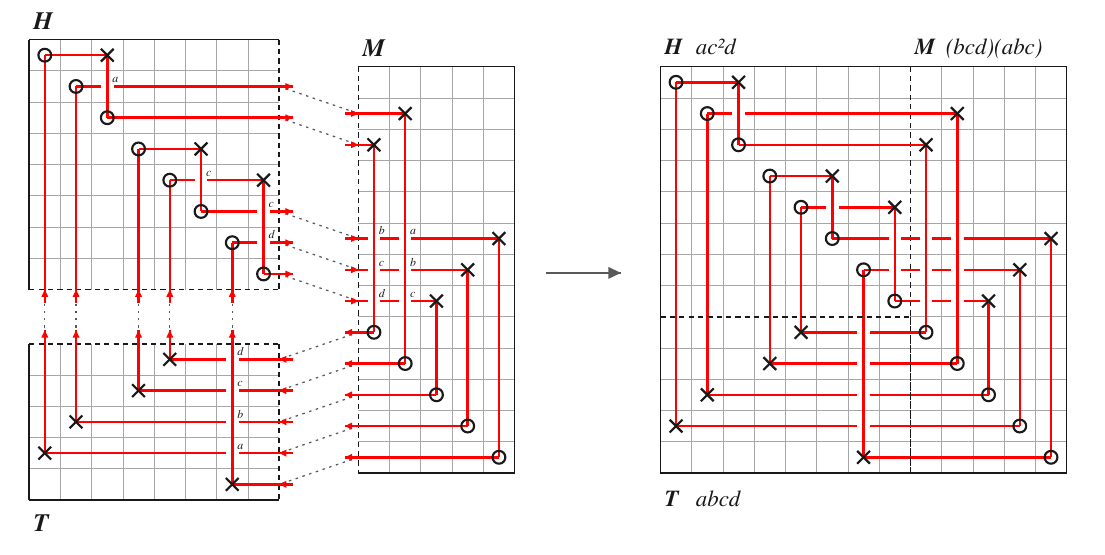}
    \caption{A diagonal grid for the closure of the $5$-strand $HMT$, where the head $H=ac^2d$, the middle part $M=(bcd)(abc)$, and the tail $T=abcd$. The original $3$-braid is $aba^2b^2ab^2a^2b$. }
    \label{fig:combined}
\end{figure}

Here ``innermost'' depends on the column. Read the upper half of the grid from left to right. Just before a column, suppose a vertical line meets $m$ horizontal strands. Number them from top to bottom, so that the strand in position $m$ is nearest the diagonal. If the strand in position $j$ turns down at an $X$, it must pass over every strand between it and the diagonal before reaching its $O$. Reading down that column therefore gives $x_jx_{j+1}\cdots x_{m-1}$. This gives a restriction of the braid word we can read directly from the grid that there cannot be another strand between a pair of adjacent $x_i$ and the diagonal. 

We use this observation to draw the stabilized representative $HMT$ of our original three-braid. For $r=1$, we just ask the upper half to have no crossings, and use the lower half to obtain $T_1=a^{p_1}b^{q_1}$.

Now we deal with the general cases with $r\ge2$. For the head, draw the power $x_i^{h_i}$ just after introducing the $(i+1)$-st strand. The strands in positions $i$ and $i+1$ are now the two innermost. Turn the strand in position $i$ down across its neighbor and then right at the diagonal $O$. The two strands have exchanged positions, so the same move again gives $x_i$. Make $h_i$ such turns before introducing the next strand, omitting the turns if $h_i=0$.

For the middle, start with all $s$ strands. Whenever $m\ge4$ remain, turn the fourth strand from the inside down across its three inner neighbors. This gives $x_{m-3}x_{m-2}x_{m-1}$. Let that strand leave the upper half at its diagonal $O$. There is now one fewer strand, which explains why the triple blocks occur in decreasing order. Finish the last three strands innermost first. 

Finally, draw the tail below the diagonal by rotating the head construction through $180^\circ$ and using the exponents $t_i$. Its starts are the upper ends in reverse order, and its ends are the upper starts in reverse order. The strand positions therefore match at both ends, giving the closure of $HMT$ as in Figure~\ref{fig:combined}.
\end{proof}

\subsection{Diagonal $3$-braids are positive} We show that any diagonal knot with braid index $3$ can be presented by the closure of a $3$-braid with at most one negative Artin generator, using \cite[Theorem 5.5]{Stoimenow3Braids17}. Then we rule out the links with no positive $3$-braid representative by showing its knot Floer homology at Maslov grading $0$ is at least rank $2$, contradicting \cite[Lemma 3.2]{Kubota25}.

The main tool is the skein exact sequence of a skein triple $(L_+,L_0,L_-)$ \cite{OSknot}. A detailed exposition can be found in \cite[Section 3]{CH}. In Equation \ref{eqt:exact} we sum over the Alexander gradings and use subscripts for Maslov gradings.
\begin{equation} \label{eqt:exact}
\ldots\to\HFK_m(L_+)\to\HFK_m(L_-)\to H_{m-1}(L_0)\to\ldots,
\end{equation}
where $H_*\cong\HFK_*(L_0)$ when $L_0$ has more components than $L_\pm$, and $H_*\cong\HFK_*(L_0)\otimes V$ when $L_0$ has less components, with $V$ a $4$-dimensional vector space with rank $1$ at Maslov Alexander bigrading $(0,1)$ and $(-2,-1)$ and rank $2$ at $(-1,0)$. 

\begin{lemma}\label{lemma:pb}
    Let $\beta$ be a positive $3$-braid. Then $\HFK_i(\hat{\beta})\cong 0$ for $i>0$ and $\HFK_0(\hat{\beta})=\F$. Moreover $\HFK_1(\widehat{\beta b^{-1}})=0$ if $\beta$ contains the word $b$. 
\end{lemma}
\begin{proof}
    The part about $\hat\beta$ follows from the same inductive argument as in \cite[Proof of Theorem 3.5]{CH}, where we resolve the positive braid at a square of a generator. All of $L_+$, $L_-$, and $L_0$ are positive braids. The inductive hypothesis therefore holds for $\HFK(L_-)$, $\HFK(L_0)$ and also $H(L_0)$. The assertion about $i>0$ immediately follows from Equation~\ref{eqt:exact}. The assertion about $i=0$ follows because $\widehat{HFK}_0(L_-)\cong\mathbb F$ is supported in the top Alexander grading and hence maps injectively into $H_{-1}(L_0)$ by \cite[Proof of Theorem~3.5]{CH}. We note that the part about $\hat\beta$ holds for braids of any strand. 

    For the part about $L_-=\wh{\beta b^{-1}}$, the skein relation at $b^{-1}$ gives $L_0=\hat\beta$, and $L_+=\wh{\beta b}$. Both $L_0$ and $L_+$ satisfy the positive braid assertion above. We see from Equation~\ref{eqt:exact} that
\[
\ldots\to\HFK_1(L_+)\to\HFK_1(L_-)\to H_{0}(L_0)\to\HFK_0(L_+)\ldots,
\]
The leftmost term vanishes, and the two rightmost terms are both $\F$ connected by an isomorphism \cite[Equation 3.3]{CH}, since they are supported in the same Alexander grading by \cite[Equation 2.1]{CH}. 
\end{proof}

\begin{proposition}
    Every diagonal link of braid index three is a positive braid. 
\end{proposition}
\begin{proof}
    It is easy to see that diagonal diagrams always represent positive links.  Suppose our link $L$ has no positive $3$-braid representative. By \cite[Theorem 5.5]{Stoimenow3Braids17}, we can write our braid as $a^{x_1}b^{y_1}\cdots a^{x_m}b^{y_m}a^{x_{m+1}}b^{-1}$, with $x_1,x_{m+1}\geq1$, $x_i\geq2$ for $2\leq i\leq m$, and $y_i\geq2$ for $1\leq i\leq m$ after cyclic permuting and interchanging $a,b$ if necessary. We prove $rank \HFK_0(L)\ge2$ for all such braid closures. 

    If any exponent exceeds its stated lower bound for some link $L_+$, consider a resolution at that $a^{x_i}$ (or $b^{y_i}$). The links $L_0$ and $L_-$ in the skein exact triangle are the closures of $a^{x_i}$ replaced by $a^{x_i-1}$ and $a^{x_i-2}$, respectively. Lemma~\ref{lemma:pb} gives $\HFK_1(L_-)\cong0$, and thus $\HFK_0(L_0)$ injects into $\HFK_0(L_+)$, so 
    \[rank\HFK_0(L_+)\ge rank\HFK_0(L_0).\]
    We can use this technique to reduce all possible braids to
    \[\beta_m=(ab^2a)^m b^{-1}=\Delta^{2m}b^{-(2m+1)},\]
    without increasing the rank in Maslov grading zero. So we only need to show $rank\HFK_0(\hat\beta_m)\ge2$. We prove this by the spectral sequence argument
    as in \cite{BM24}, using the spectral sequence of deleting components \cite{OSlink,BG15}. 

    The closure $\widehat{\beta_m}$ is a link of two components. We first compute its genus (defined as the maximal non-vanishing Alexander grading of $\HFK$ as in \cite{CH}). Write $(ab^2a)^m=Rba$. Then $\widehat{\beta_m}=R(bab^{-1})$, where $bab^{-1}$ is a single band joining disks one and three. The resulting surface has three disks and $4m-1$ bands. Thus $g(\widehat{\beta_m})\leq (2-(4-4m))/2=2m-1$ by~\cite[Theorem 1.1]{Ni06}.
    
    We denote $C_1$ to be the first strand of $\beta$ and $C_2$ to be the component of the second and third strands of $\beta$. We observe that both $C_i$ are unknots, with linking number $lk(C_1,C_2)=2m$. Following \cite{BM24}, there are spectral sequences, for $i=1,2$, from $\wh{HFL}(\hat{\beta},a_1,a_2)$ to $\HFK(C_i,a_i-\frac{1}{2}lk(C_1,C_2))\otimes(\F[0,0]\oplus\F[-1,0])\cong\F[0,0]\oplus\F[-1,0]$, because $C_i$ are unknots. Since $lk(C_1,C_2)=2m$, $\wh{HFL}_0(\hat\beta)$ supports in both $a_1=m$ and $a_2=m$. When collapsing Alexander multi-grading, $\HFK(\hat\beta)$ must vanish in Alexander grading $2m$ because $\hat\beta$ has genus at most $2m-1$, so $\wh{HFL}_0(\hat\beta)$ cannot support in Alexander multi-grading $(m,m)$. This implies that the classes in $a_1=m$ and $a_2=m$ are two independent classes, which finishes the proof. 
\end{proof}

\section{A positive braid that is not diagonal}
We classify all prime diagonal knots of genus up to $5$.
In this subsection, we describe an algorithm for generating all diagonal grid diagrams of knots with a fixed genus.

\begin{definition}
A positive $n$-braid $w \in B_n$ is called \textbf{good} if $w$ is trivial or can be written as
\[
w = \tau_{m_1}\cdots\tau_{m_l},
\]
where $\tau_i = \sigma_{i}\sigma_{i-1}\cdots\sigma_1$ and $1 \leq m_k \leq n-1$ for each $k = 1, \dots, l$.
\end{definition}

\begin{definition}\label{dfn:diagonal data}
A \textbf{diagonal datum} $(d, (a_n)_{n=1}^{2d-3}, \bm{w}, \bm{w'})$ consists of the following:
\begin{itemize}
    \item[(1)] an integer $d \geq 3$,
    \item[(2)] a sequence $(a_n)_{n=1}^{2d-3}$ of integers such that $a_1 = a_{2d-3} = 2$, $a_i \geq 2$, and $|a_i - a_{i+1}| = 1$ for $i = 1, \dots, 2d-4$, and
    \item[(3)] two tuples of good braids $\bm{w} = (w_1, \dots, w_{2d-4})$ and $\bm{w'} = (w'_1, \dots, w'_{2d-4})$, where $w_i \in B_{a_i}$ and $w'_i \in B_{a_{2d-2-i}}$
    for $i = 1, \dots, 2d-4$.
\end{itemize}
\end{definition}

\begin{figure}
    \centering
    \includegraphics[width=\textwidth]{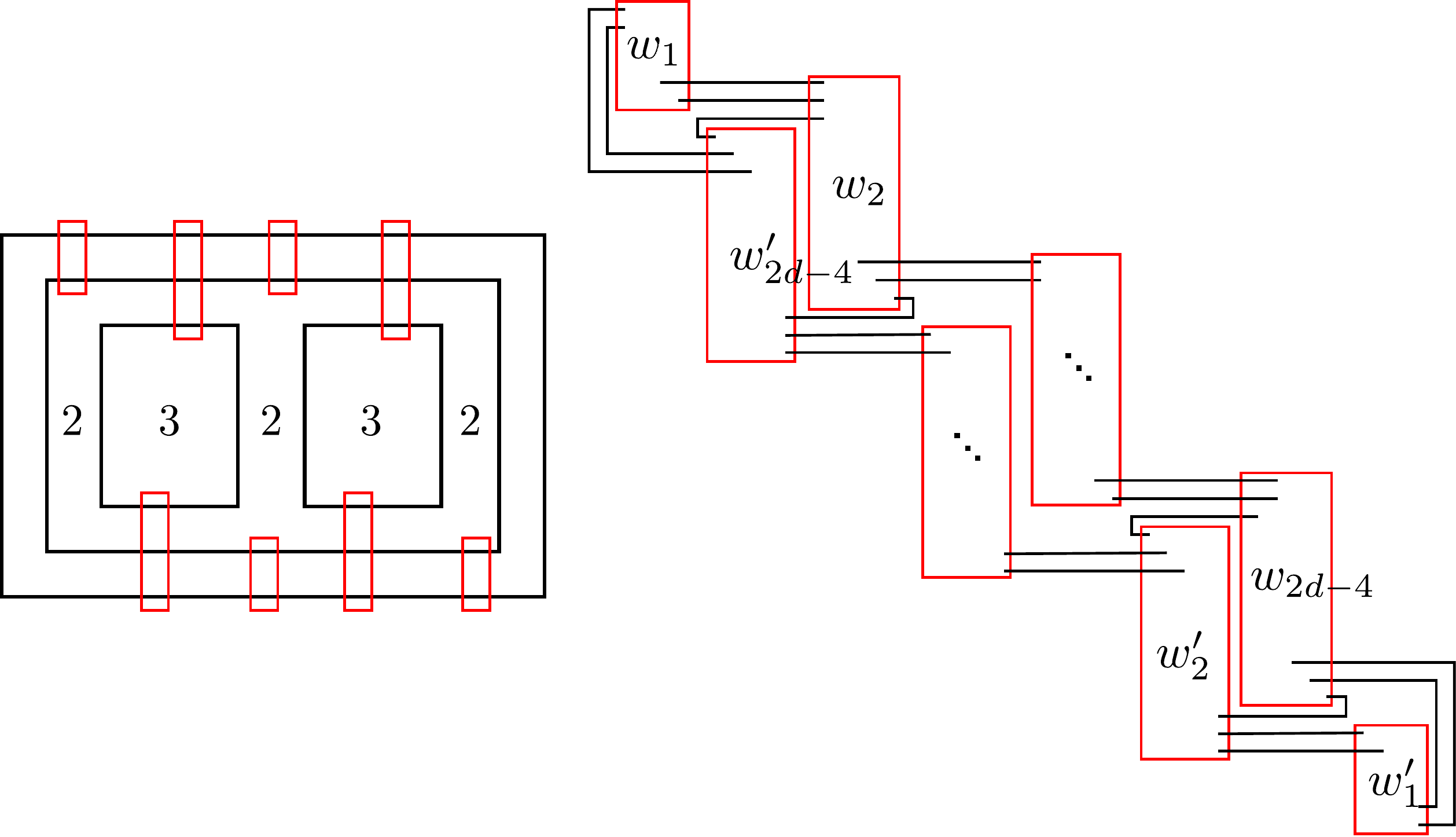}
    \caption{Left: Seifert disks corresponding to the sequence $2, 3, 2, 3, 2$. Right: the resulting diagonal grid diagram, where each red box contains a good braid.}
    \label{fig:diagonal_generate}
\end{figure}

It is straightforward to verify that any diagonal datum $(d, (a_n), \bm{w}, \bm{w'})$ determines a diagonal grid diagram, and conversely, any prime diagonal grid diagram can be represented by a diagonal datum.
If a diagonal datum $(d, (a_n), \bm{w}, \bm{w'})$ represents a knot, its genus is given by $g = (c - d + 1)/2$, where $c$ is the total number of crossings in $\bm{w}$ and $\bm{w'}$.
Figure~\ref{fig:diagonal_generate} illustrates how a diagonal datum determines a diagonal grid diagram.

A diagonal grid diagram is called \textbf{reduced} if it cannot be transformed into another diagonal grid diagram representing the same link with fewer Seifert disks.

\begin{proposition}\label{prop:diagonal knot is finite}
For any fixed integer $g \geq 0$, the number of reduced diagonal grid diagrams representing diagonal knots of genus $g$ is finite.
\end{proposition}
\begin{proof}
For any diagonal grid diagram $\mathbb{G}$ representing a diagonal knot, the underlying simple graph of its Seifert graph is a tree.
Furthermore, if $\mathbb{G}$ is reduced, any two distinct vertices of its Seifert graph are either non-adjacent or connected by at least two edges.
Therefore, any reduced diagonal grid diagram with $d$ Seifert disks and $c$ crossings representing a knot of genus $g$ satisfies $c \geq 2(d-1)$ and $c - d + 1 = 2g$.
Combining these relations yields $d \leq 2g + 1$ and $c = 2g + d - 1 \leq 4g$.
Since $g$ is fixed, both $d$ and $c$ are bounded above.
There are only finitely many trees with $d$ vertices, and hence only finitely many Seifert graphs with $d$ vertices and $c$ edges.
For each such Seifert graph, there are finitely many choices for the sequence $(a_n)$ and the tuples of good braids $\bm{w}, \bm{w'}$ with total crossing number $c$.
Consequently, the number of reduced diagonal grid diagrams for genus $g$ diagonal knots is finite.
\end{proof}

We now describe an algorithm to generate all diagonal knots of genus $g$:
\begin{enumerate}
    \item For each $d = 3, \dots, 2g+1$, consider all sequences $(a_n)_{n=1}^{2d-3}$ satisfying condition (2) in Definition~\ref{dfn:diagonal data}.
    \item Set $c = 2g + d - 1$. For each sequence above, list all pairs of tuples of good braids $\bm{w}, \bm{w'}$ whose total crossing number is $c$.
    \item Construct the diagonal grid diagram determined by each diagonal datum $(d, (a_n), \bm{w}, \bm{w'})$, and retain only those that represent a single-component knot rather than a multi-component link.
\end{enumerate}
Proposition~\ref{prop:diagonal knot is finite} guarantees that this algorithm generates at least one reduced diagonal grid diagram for every diagonal knot of genus $g$.

To reduce the computational cost of the algorithm, we utilize the following facts:
\begin{itemize}
    \item The case $d=2$ yields only torus knots $T(2,q)$. Therefore, our algorithm starts at $d=3$, yet torus knots $T(2,q)$ are still generated.
    \item If a grid diagram $\mathbb{G}$ represents an oriented link $L$, then the grid diagram obtained by rotating $\mathbb{G}$ by $180$ degrees represents $L$ with its orientation reversed. Since we classify unoriented knot types, it suffices to generate only diagonal grid diagrams that have at least as many crossings above the diagonal line as below it.
    \item For an $n \times n$ diagonal grid diagram $\mathbb{G}$, define a permutation $\sigma_{\mathbb{X}} \in S_n$ by letting $\sigma_{\mathbb{X}}(i)$ be the row index of the $X$-marking in the $i$-th column. Then $\mathbb{G}$ represents a knot if and only if $\sigma_{\mathbb{X}}$ is an $n$-cycle.
    \item If two adjacent Seifert disks are connected by a single half-twisted band, then the diagonal grid diagram is not reduced.
    \item Suppose that there are exactly two bands connected to an innermost Seifert disk and they are not separated by the diagonal line. Then we can locally regard a good braid containing these bands together with adjacent good braids as a positive $n$-braid $\beta$. By \cite[Lemma~4.4]{Nakamura}, $\beta$ contains two successive crossings. By the definition of good braids, such two successive crossings occur only on the two innermost strands in some good braids consisting $\beta$.
    \item There is an algorithm to determine whether a knot $K$ represented by an $n \times n$ diagonal grid diagram $\mathbb{G}$ is prime. Specifically, the proof of \cite[Theorem~1.8]{Kubota25} implies that when $\mathbb{G}$ is minimal as a diagonal grid diagram, $K$ is not prime if and only if there exists an $m \times m$ square region containing exactly $m$ $O$-markings and $(m-1)$ $X$-markings for some $1 < m < n-1$.
\end{itemize}

Finally, we determine the knot types of the generated prime diagonal knots by computing their Alexander polynomials and knot Floer homologies, as well as by converting the diagrams into braid representations.
A complete list of positive braid knots of genus up to $5$ is given in \cite[Figure~14]{BLL18}.
By comparing this list with our computational results, we obtain Theorem~\ref{thm:13n5016}.
A complete list of prime diagonal knots of genus up to $5$ is provided in Appendix~\ref{app:A}.
The source code of the program used to obtain this table is available at \cite{Kubota-homepage}.

\section{A family of diagonal knots that are not positive braid closures}
\begin{figure}[t]
\centering
\includegraphics[width=\textwidth]{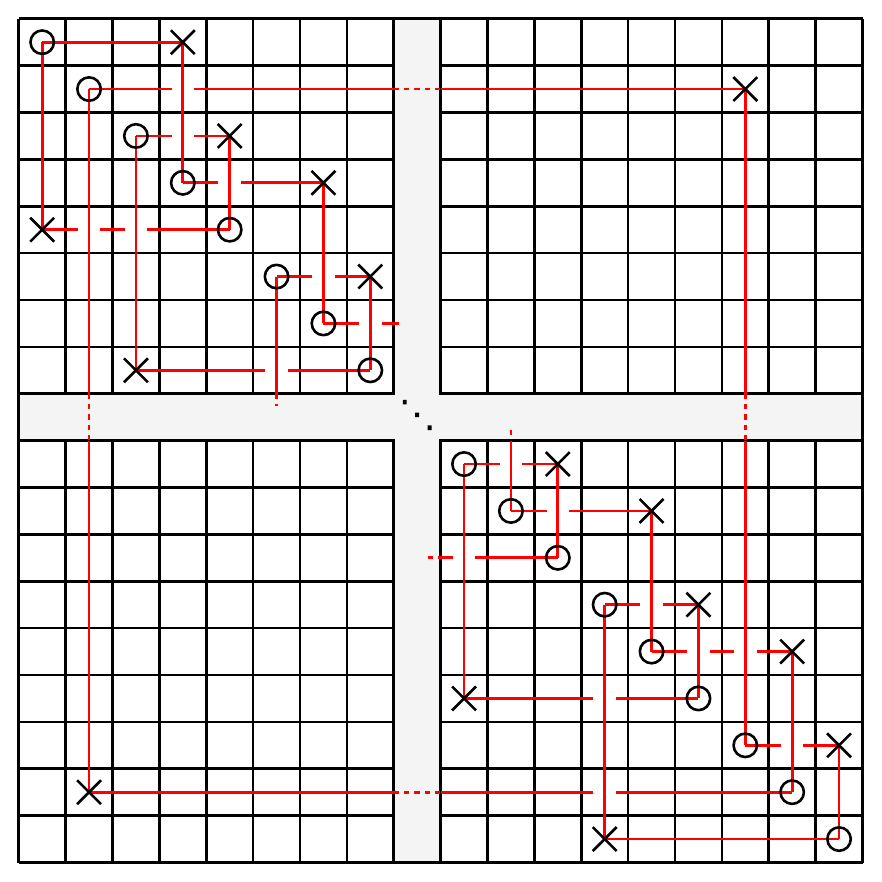}
\caption{Diagrams for knots $D_n$ with grid size $(3n-1)$.}\label{fig:dn}
\end{figure}

We extend the example $14n_{5644}$ of \cite[Proposition 1.4]{CH} to the entire $D_n$ family of Theorem \ref{thm:dn}. 
Let $T_n$ be a plane tree with one central vertex, one arm of length $1$, and $(n-1)$ arms of length $2$. The trees $T_5$ and $T_6$ are presented as the trees of $14n_{5644}$ and the last 17 crossing knot in \cite{positive-braid-knot-list}. Let $S_n$ be the plumbing surface obtained by plumbing positive Hopf bands along the tree $T_n$. The knots $D_n$ are the boundaries of $S_n$, with diagonal diagrams as in Figure \ref{fig:dn}. 

We obstruct braid positivity using Ito's Alexander polynomial result \cite[Corollary 2]{Ito22}. In our paper, we use $a_i$ as the Alexander coefficients. For a knot $K$ of genus $g$, write \[ \Delta_K(t)=\sum_{i=-g}^{g}a_i t^i,\qquad \Delta_K(1)=1.\]
Ito uses $a_i$ for Conway polynomials. To avoid confusion, we translate his bound as follows.

\begin{proposition}\cite[Corollary 2]{Ito22}\label{prop:Ito}
    Let $K$ be a positive braid knot of genus $g\ge2$ and $p(K)$ be the number of prime factors. Then the coefficients for the Alexander polynomials satisfy
    \[a_g=1,\qquad a_{g-1}=-p(K)\]
    Moreover, when $p(K)=1$, we have
    \[1-2g\leq a_{g-2}\leq 1.\]
\end{proposition}
\begin{proof}
    From Ito's result, we can substitute the variable in the Conway polynomial as $t^{1/2}-t^{-1/2}$ to get the Alexander polynomial:
\begin{equation}\label{eqt:Ito}
    \begin{aligned}
\Delta_K(t)&=(t^{1/2}-t^{-1/2})^{2g}+(2g-p(K))(t^{1/2}-t^{-1/2})^{2g-2}\\
&\quad+c(t^{1/2}-t^{-1/2})^{2g-4}+O(t^{g-3}),
\end{aligned}
\end{equation}
for some $c$. Expanding the first two terms of Equation \ref{eqt:Ito} proves the statement about $a_g$ and $a_{g-1}$. If $p(K)=1$, Ito further showed that $2g^2-7g+3\leq c\leq 2g^2-5g+3$. Expanding the first three terms proves the statement about $a_{g-2}$.  
\end{proof}

\begin{proof}[Proof of Theorem \ref{thm:dn}] The knots $D_5$ ($14n_{5644}$) and $D_6$ (the last 17 crossing knot) are not positive braids, because they have no positive braid representative in Lewark's list \cite{positive-braid-knot-list}. We use Proposition \ref{prop:Ito} for $n\ge7$.

We compute its Alexander polynomial from its Seifert matrix. The cores of the Hopf bands form a basis of $H_1(S_n;\mathbb{Z})$. We denote the central core $h$, the short-arm core $s$, and the long arms $h-x_i-y_i$  for $1\leq i\leq n-1$. In the following ordered basis
\[ (h,s,x_1,\ldots,x_{n-1},y_1,\ldots,y_{n-1}), \] a Seifert matrix can be presented as \begin{equation}\label{eq:seifert} V_n= \begin{pmatrix} 1&1&\mathbf{1}^T_{n-1} &0\\ 0&1&0&0\\ 0&0&I_{n-1}&I_{n-1}\\ 0&0&0&I_{n-1} \end{pmatrix}. \end{equation} 
The Alexander polynomial is given by \[ \Delta_{D_n}(t)=t^{-n}\det(tV_n-V_n^{T}). \]
Let $u=t-1$ and $q=t^2-t+1$. Reorder the rows and columns as $h,s,x_1,y_1,\ldots,x_{n-1},y_{n-1}$. Each $(x_i,y_i)$ diagonal block of $tV_n-V_n^T$ is of the form
$$
\begin{pmatrix}
u&t\\
-1&u
\end{pmatrix},
$$
whose determinant is $q$. Expanding along the first row, we obtain
\begin{align*}
\det(tV_n-V_n^T)
&=u q^{n-1}\left(u+\frac{t}{u}+(n-1)\frac{tu}{q}\right)\\
&=q^n+(n-1)t(t-1)^2q^{n-2}.
\end{align*}
Thus
\begin{equation}\label{eq:alexander}
\Delta_{D_n}(t)=t^{-n}q^{n-2}\bigl(q^2+(n-1)t(t-1)^2\bigr).
\end{equation}
Since $\Delta_{D_n}(t)$ has breadth $2n$, we conclude that $g(D_n)$ is exactly $n$. The three leading terms can be computed by
\[
\begin{aligned}
q^n&=t^{2n}-nt^{2n-1}+\binom{n+1}{2}t^{2n-2}+O(t^{2n-3}),\\
t(t-1)^2q^{n-2}&=t^{2n-1}-nt^{2n-2}+O(t^{2n-3}).
\end{aligned}
\]
Since $t^n\Delta_{D_n}(t)=q^n+(n-1)t(t-1)^2q^{n-2}$, we have
\[
a_n=1,\qquad a_{n-1}=-1,\qquad
a_{n-2}=\binom{n+1}{2}-n(n-1)=-\frac{n(n-3)}2.
\]

If $D_n$ were braid positive, its coefficient $a_{n-1}=-1$ would force $p(D_n)=1$, i.e. $D_n$ is prime, using Proposition \ref{prop:Ito}. Since $g(D_n)=n$, again by Proposition \ref{prop:Ito}, we have \[ -\frac{n(n-3)}2\geq 1-2n \quad\Longleftrightarrow\quad n^2-7n+2\leq0. \] This is not possible for $n\geq7$.
\end{proof}

\appendix
\section{A list of prime diagonal knots of genus up to 5}
\label{app:A}

\begin{longtable}{
  >{\centering\arraybackslash}m{0.07\linewidth}
  >{\centering\arraybackslash}m{0.37\linewidth}
  @{\quad}
  >{\centering\arraybackslash}m{0.07\linewidth}
  >{\centering\arraybackslash}m{0.37\linewidth}
}
\caption{A list of prime diagonal knots of genus at most five.}
\label{tab:knots}\\

\toprule
Knot  & Grid Diagram
& Knot  & Grid Diagram \\
\midrule
\endfirsthead

\toprule
Knot & Grid Diagram
& Knot  & Grid Diagram \\
\midrule
\endhead

$3_1$ & \includegraphics[width=\linewidth]{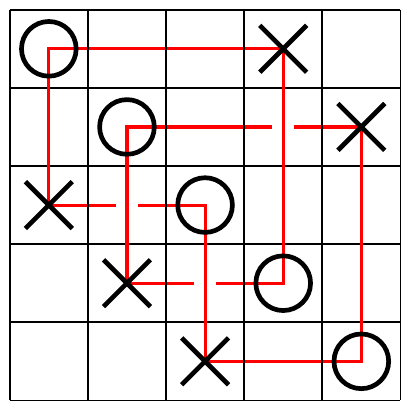}
& $5_1$ & \includegraphics[width=\linewidth]{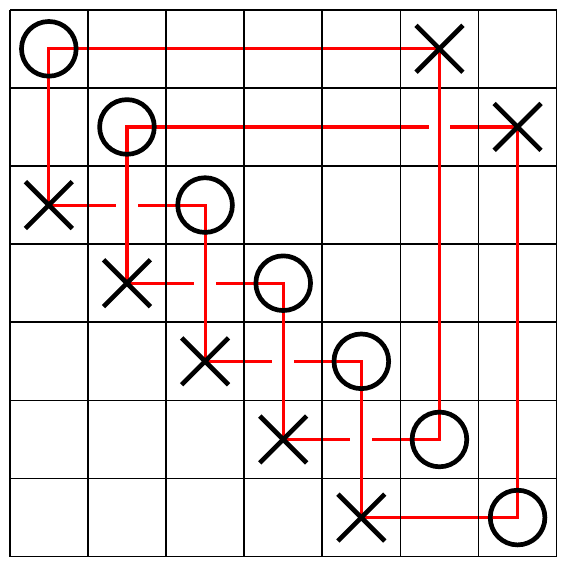} \\

$7_1$ & \includegraphics[width=\linewidth]{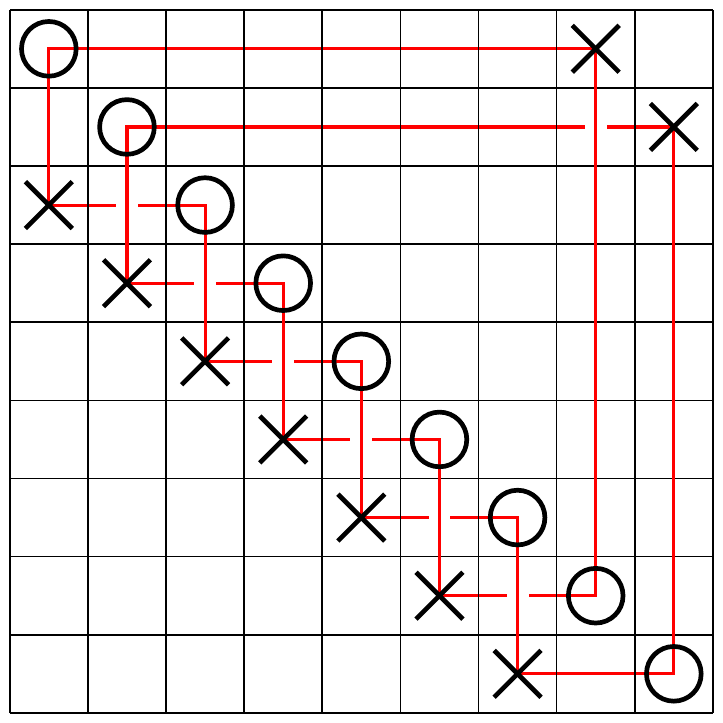}
& $8_{19}$ & \includegraphics[width=\linewidth]{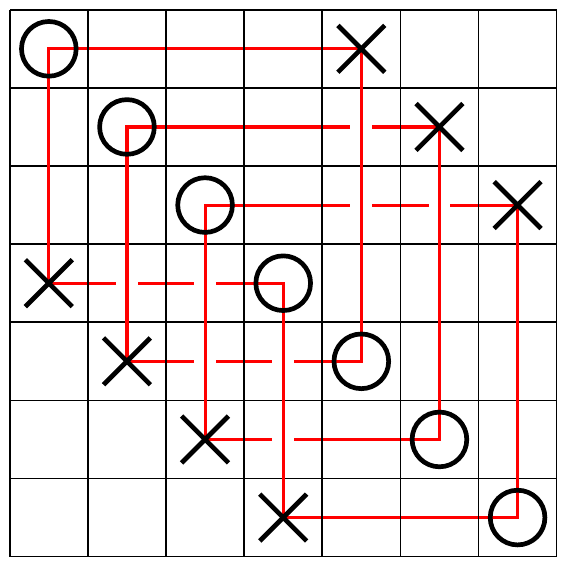} \\

$9_1$ & \includegraphics[width=\linewidth]{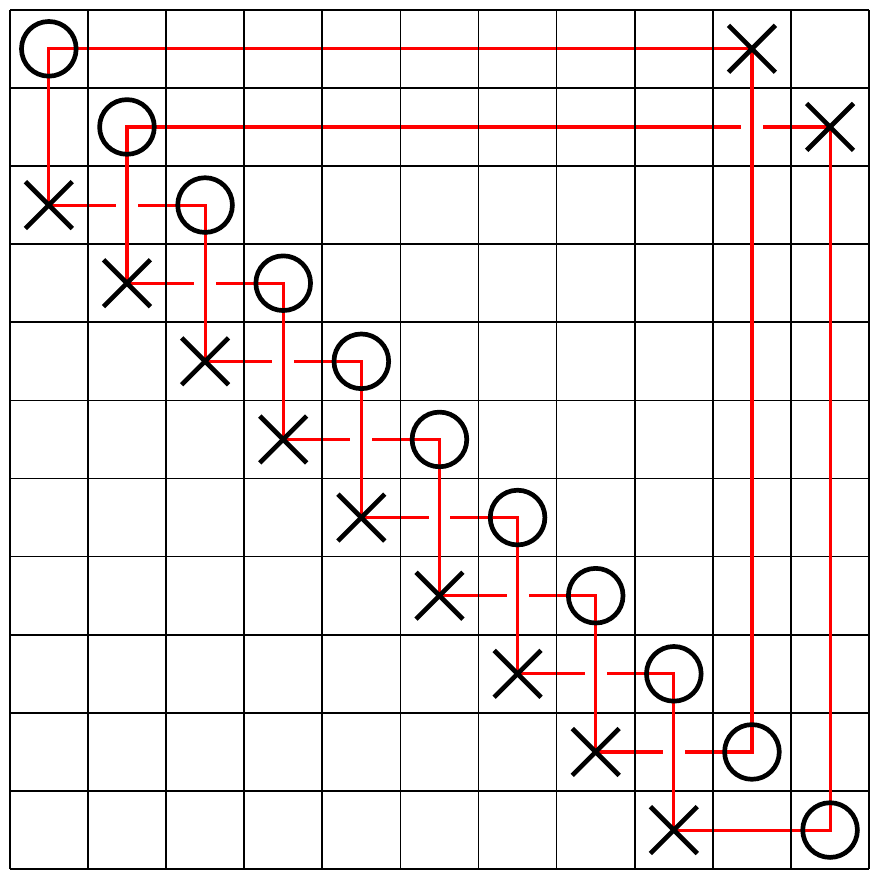}
& $10_{124}$ & \includegraphics[width=\linewidth]{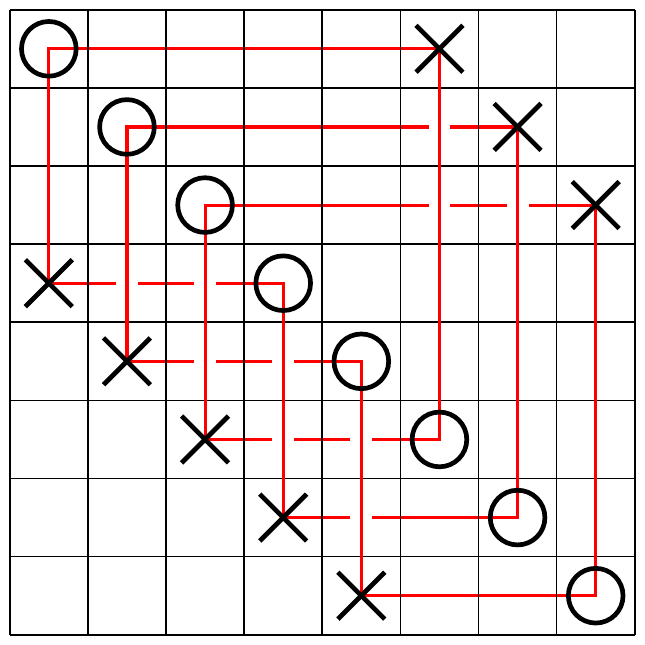} \\

$10_{139}$ & \includegraphics[width=\linewidth]{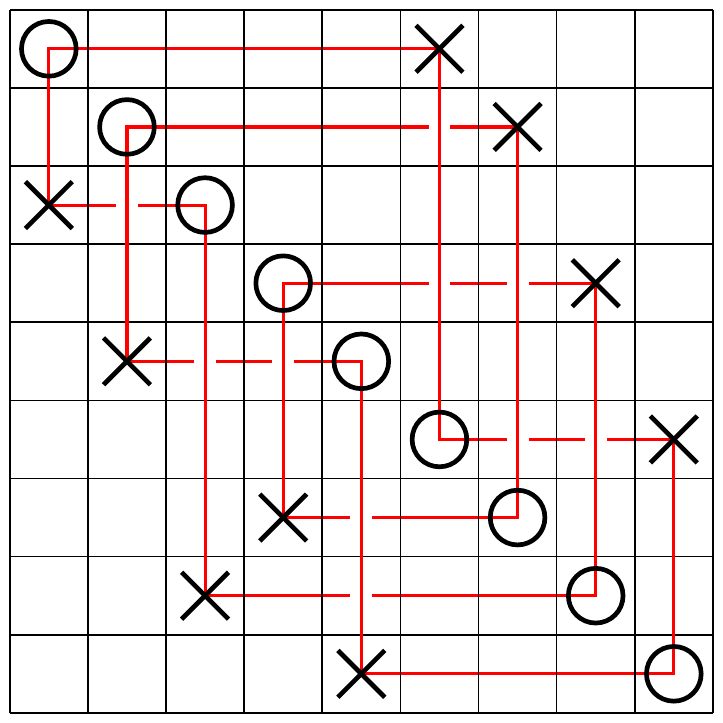}
& $10_{152}$ & \includegraphics[width=\linewidth]{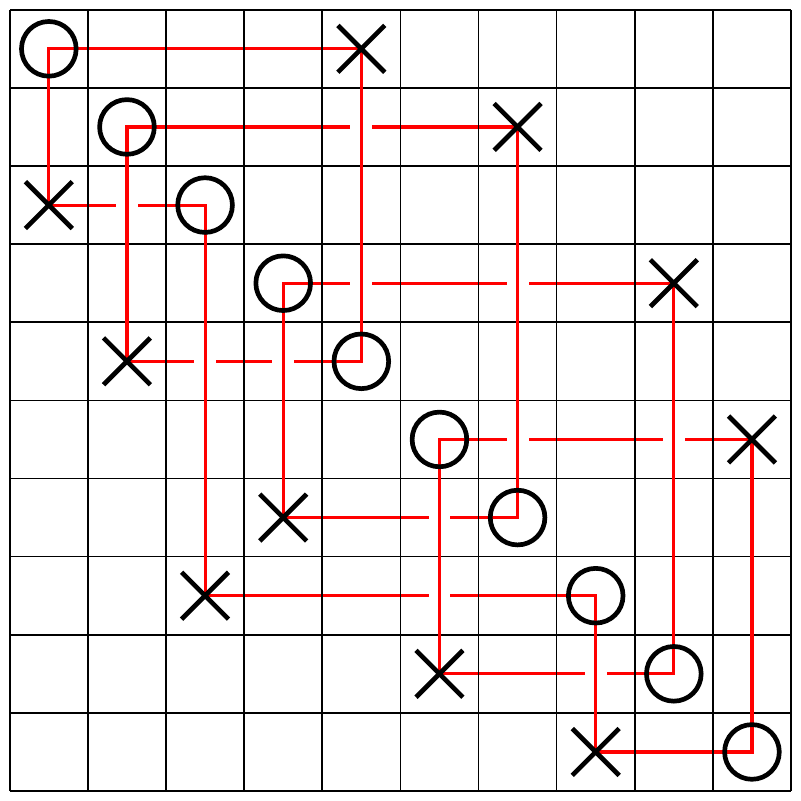} \\

$11a_{367}$ & \includegraphics[width=\linewidth]{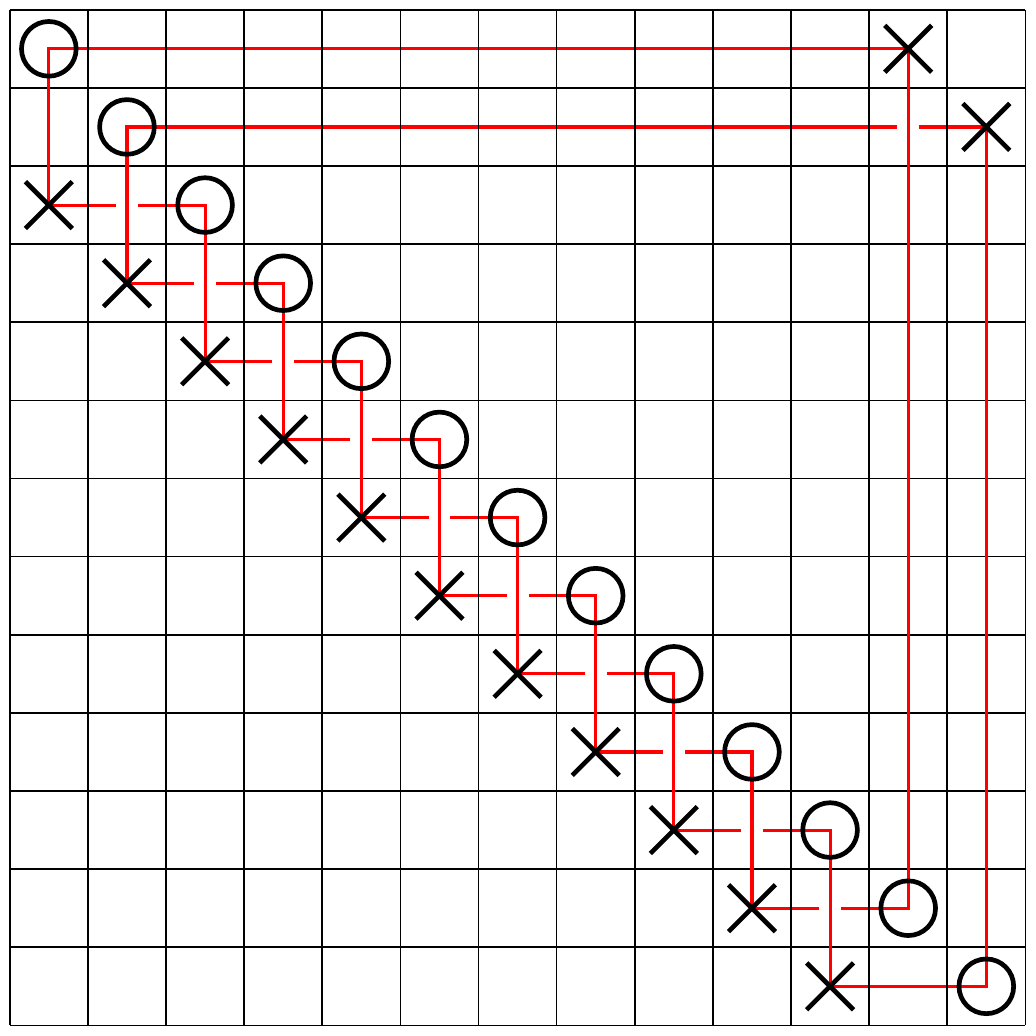}
& $11n_{77}$ & \includegraphics[width=\linewidth]{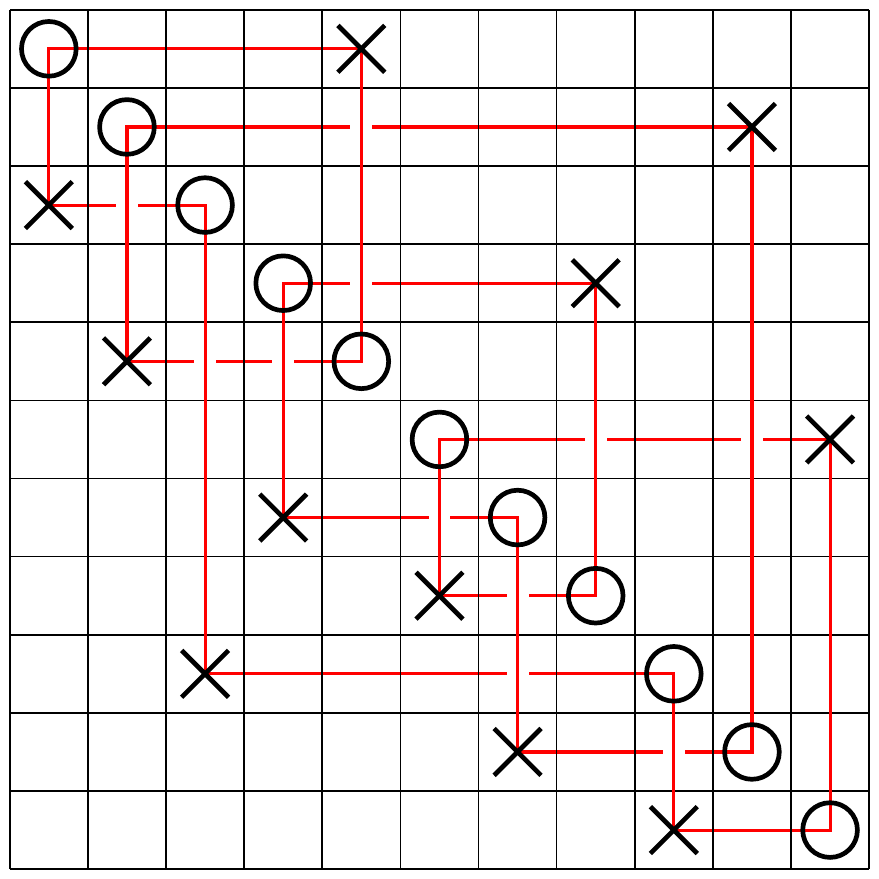} \\

$12n_{242}$ & \includegraphics[width=\linewidth]{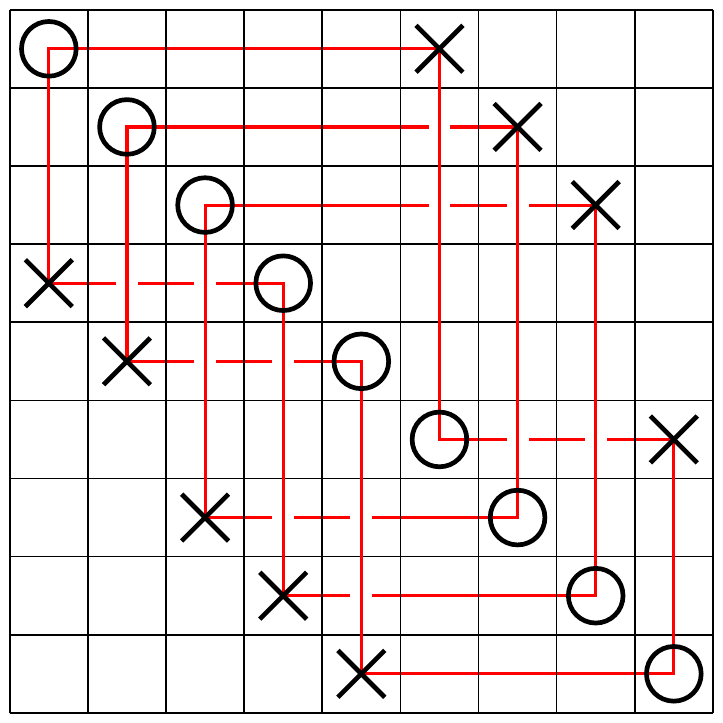}
& $12n_{472}$ & \includegraphics[width=\linewidth]{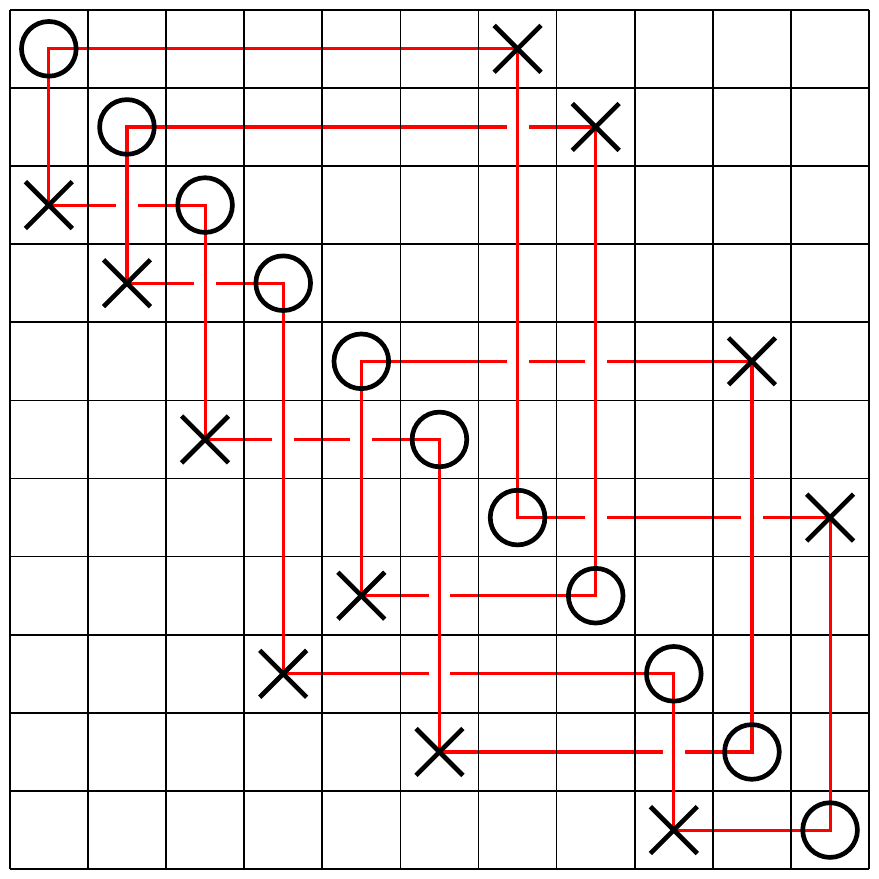} \\

$12n_{574}$ & \includegraphics[width=\linewidth]{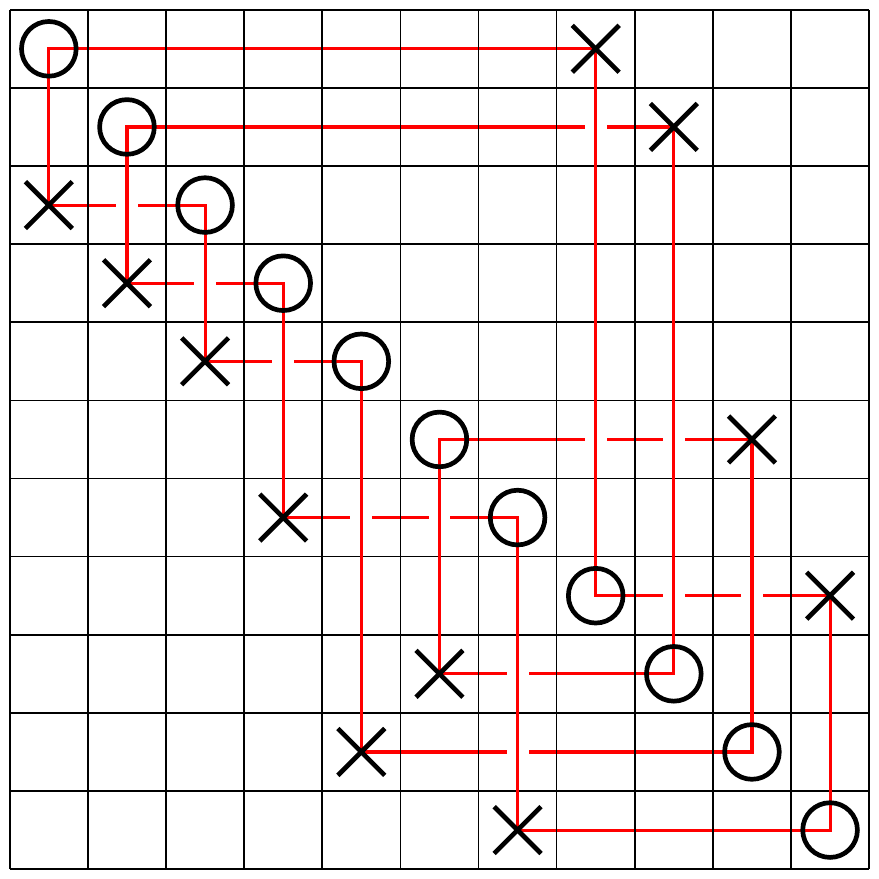}
& $12n_{679}$ & \includegraphics[width=\linewidth]{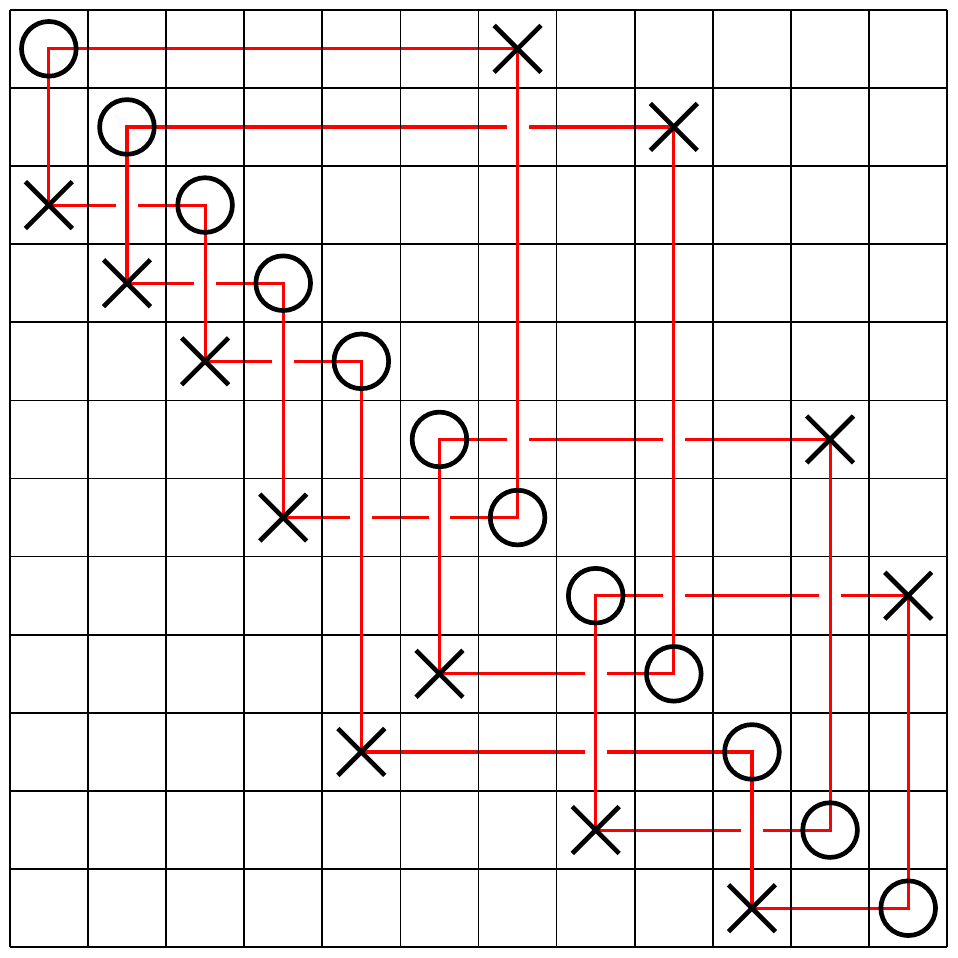} \\

$12n_{688}$ & \includegraphics[width=\linewidth]{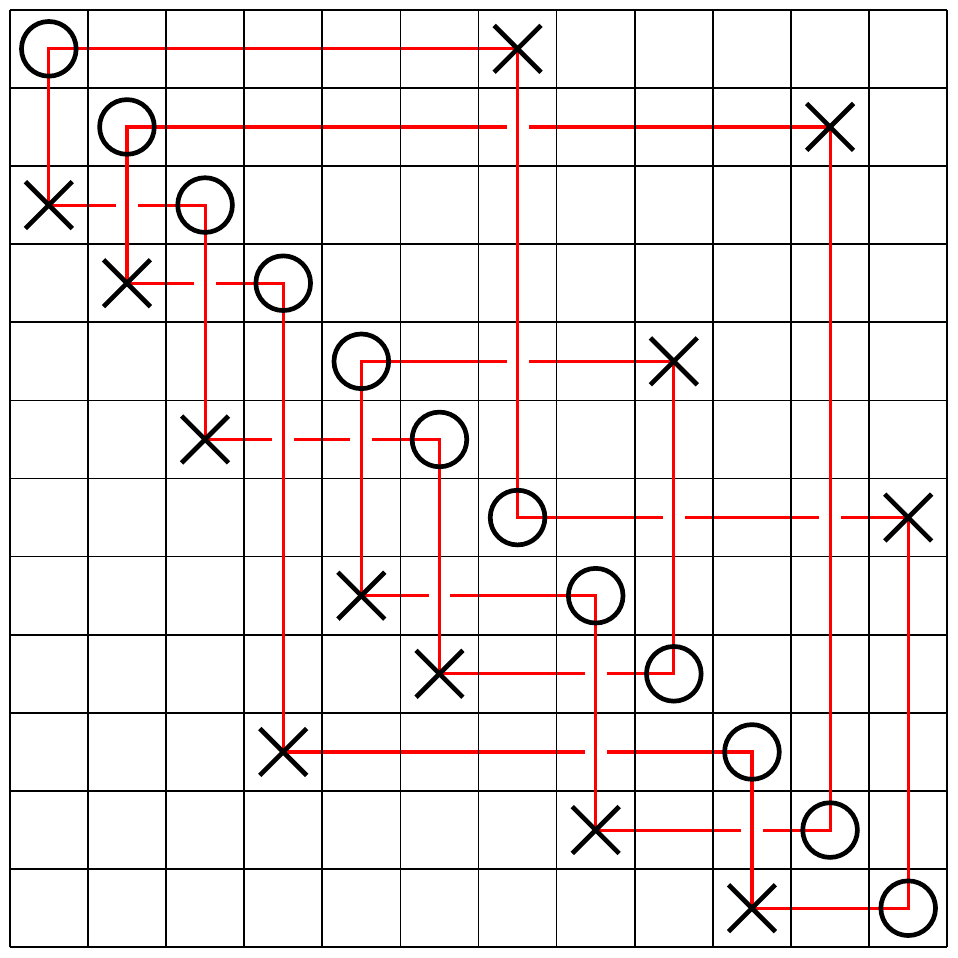}
& $12n_{725}$ & \includegraphics[width=\linewidth]{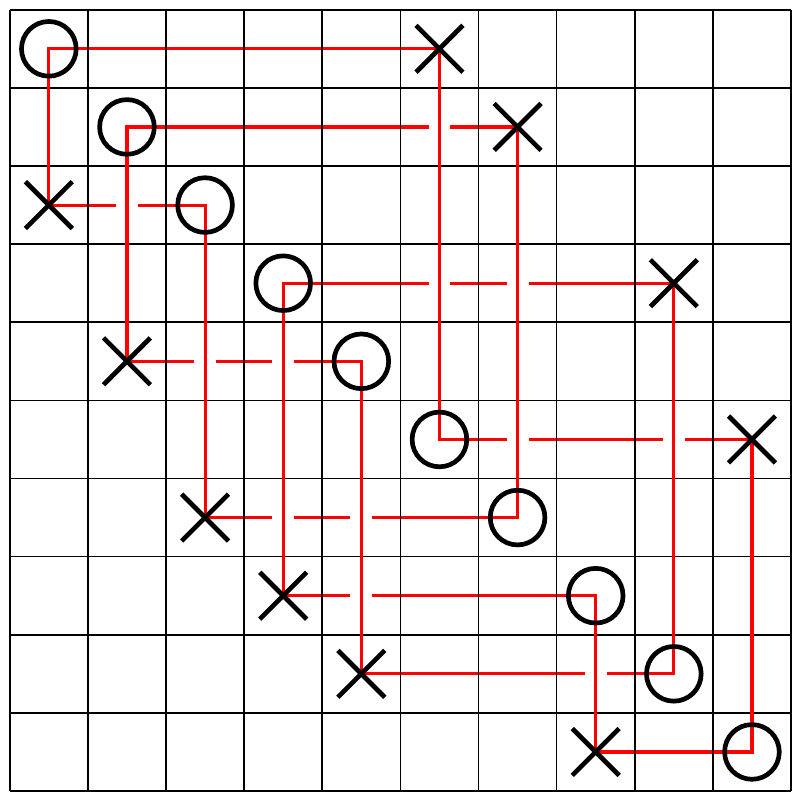} \\

$12n_{888}$ & \includegraphics[width=\linewidth]{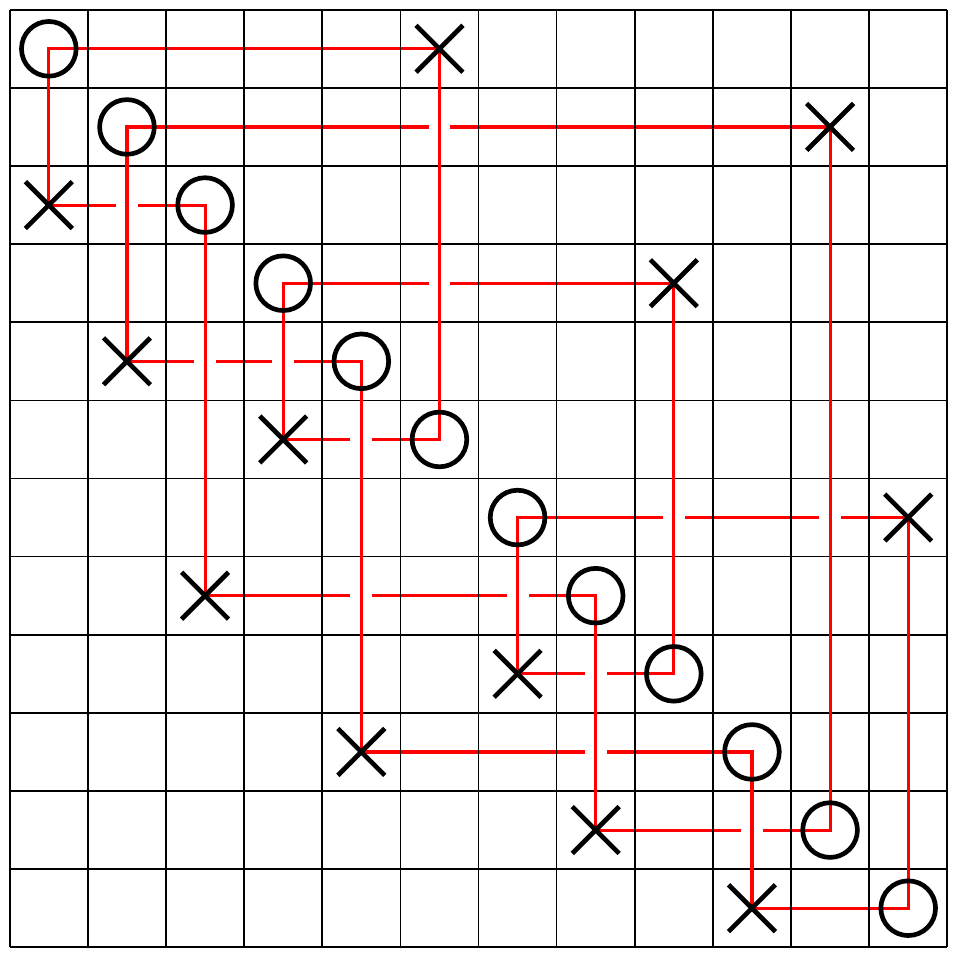}
& $13n_{241}$ & \includegraphics[width=\linewidth]{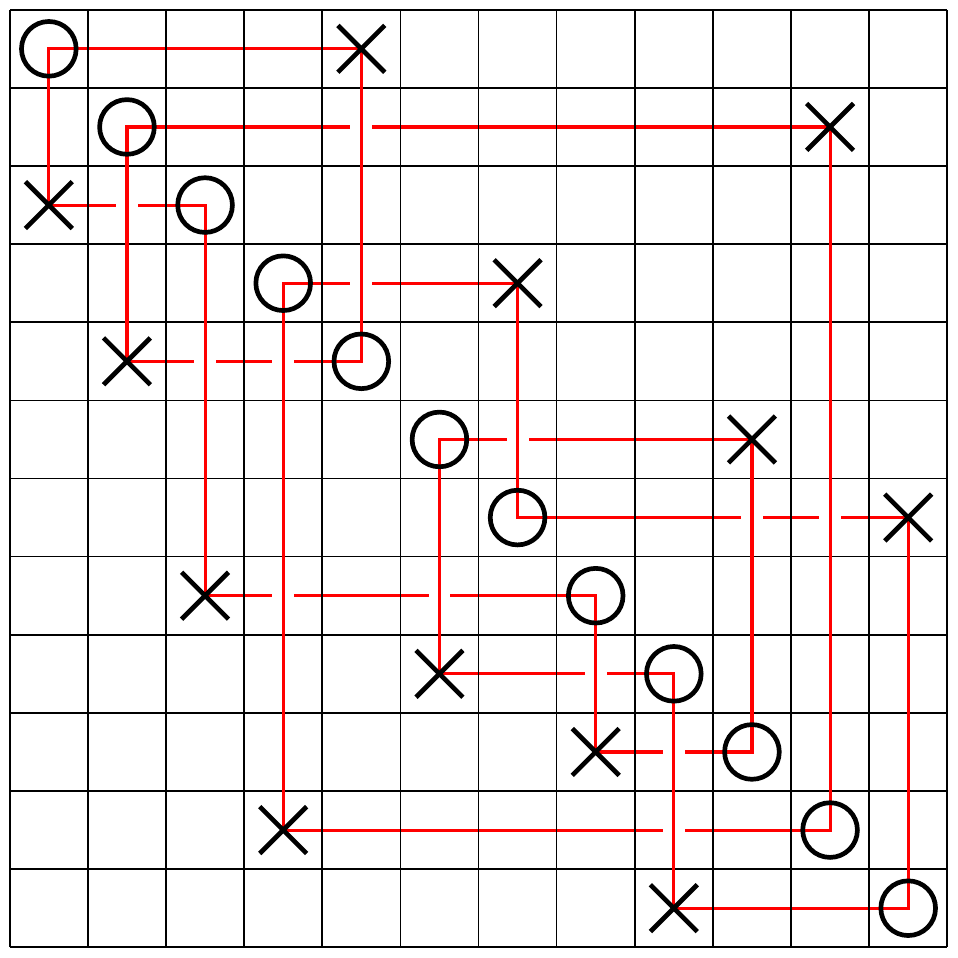} \\

$13n_{300}$ & \includegraphics[width=\linewidth]{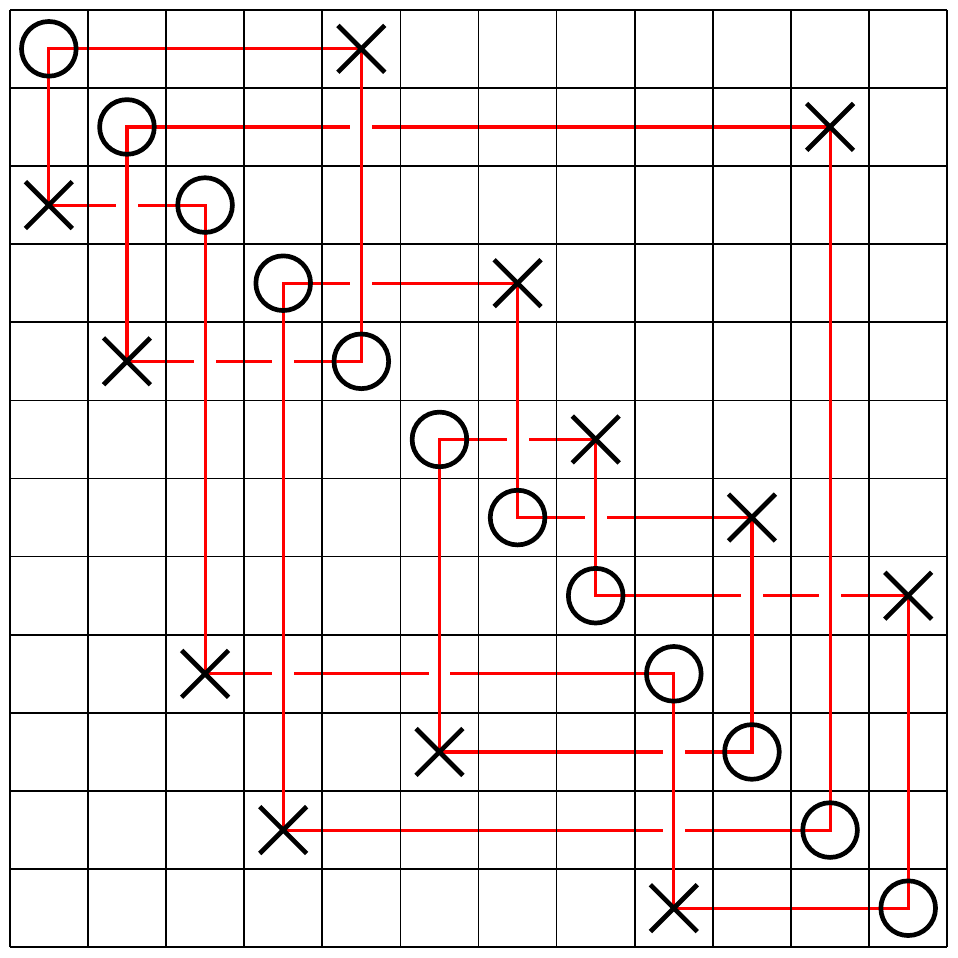}
& $13n_{604}$ & \includegraphics[width=\linewidth]{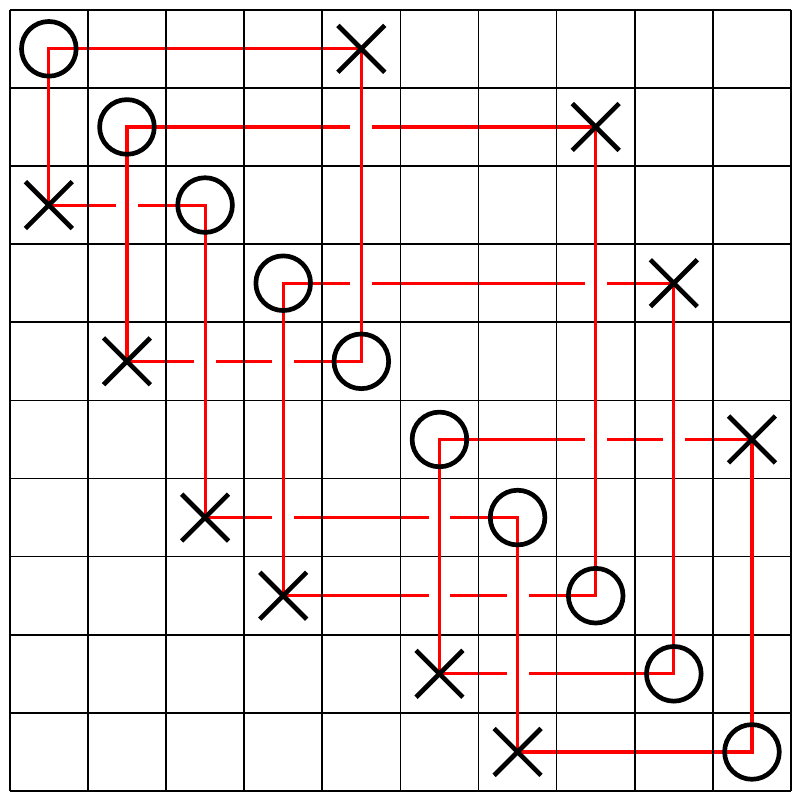} \\

$13n_{981}$ & \includegraphics[width=\linewidth]{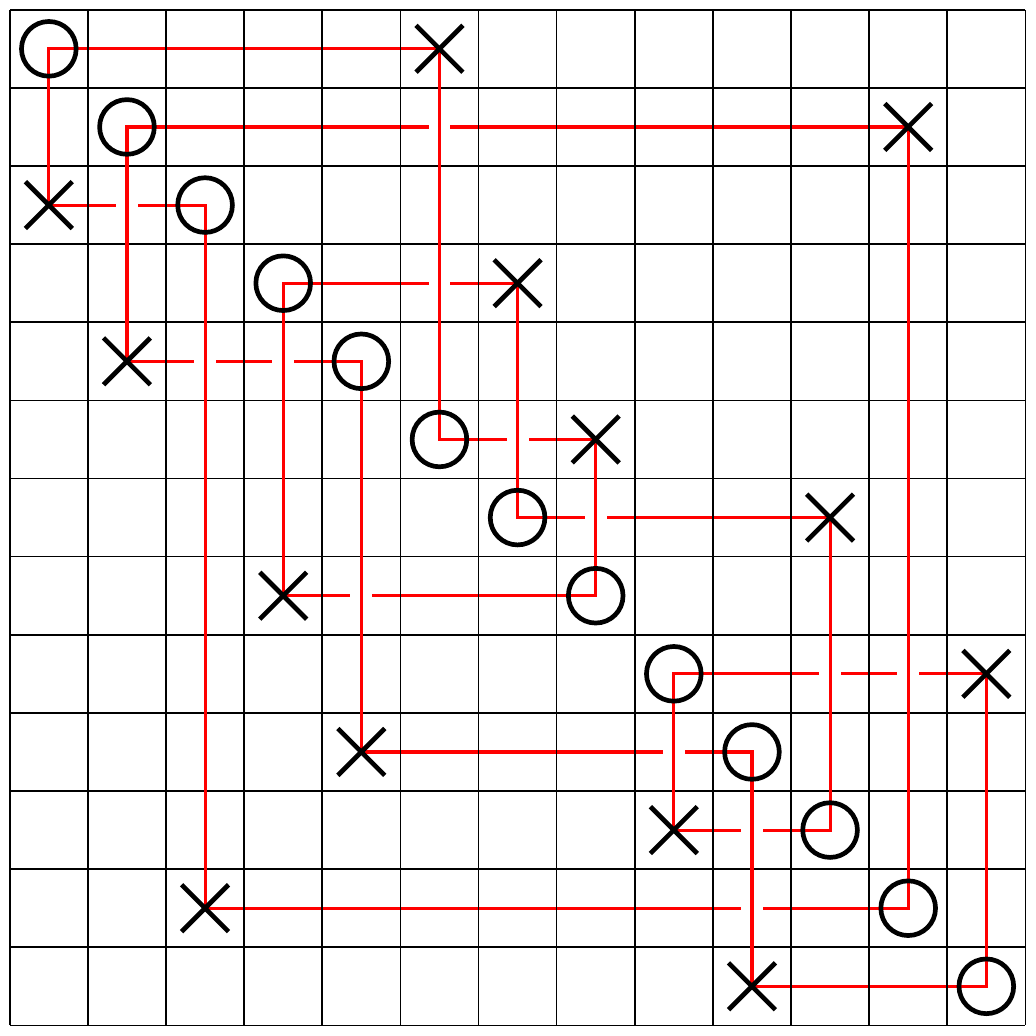}
& $13n_{1104}$ & \includegraphics[width=\linewidth]{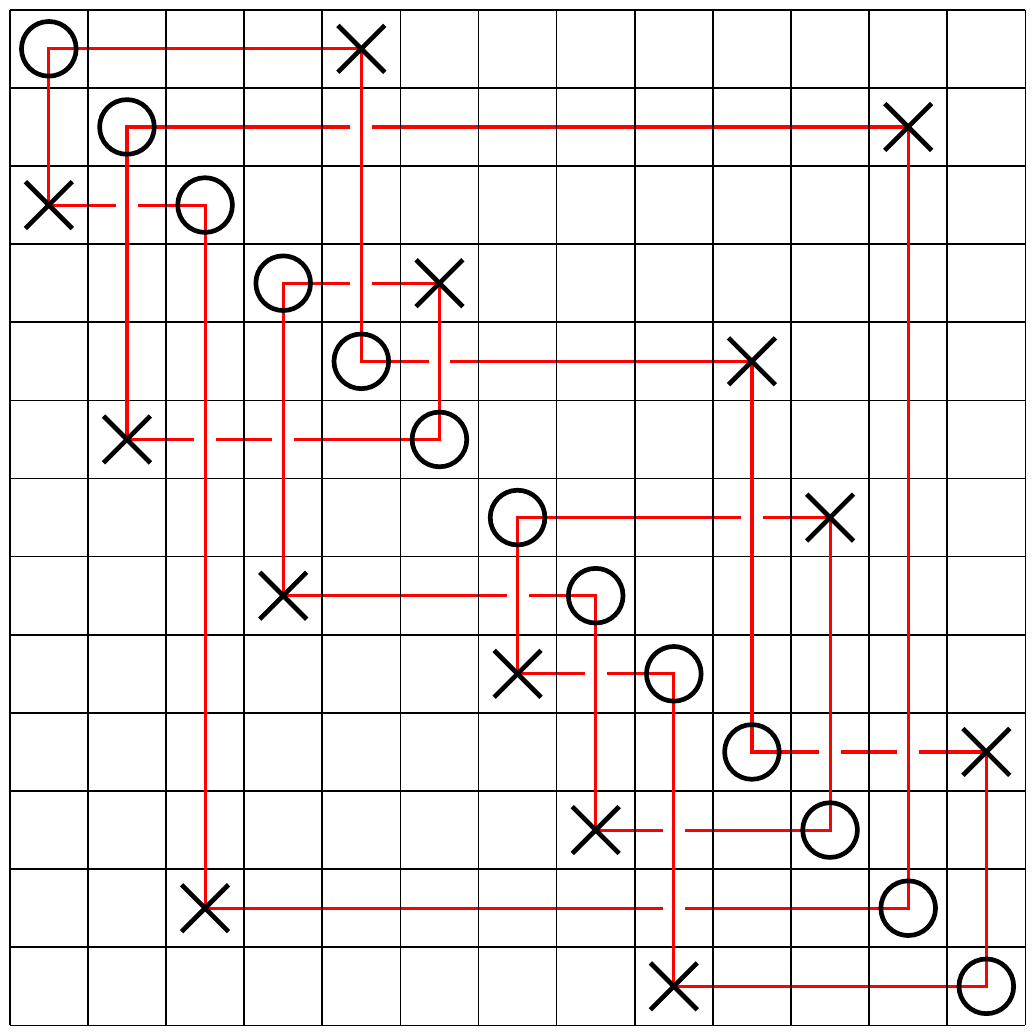} \\

$13n_{1176}$ & \includegraphics[width=\linewidth]{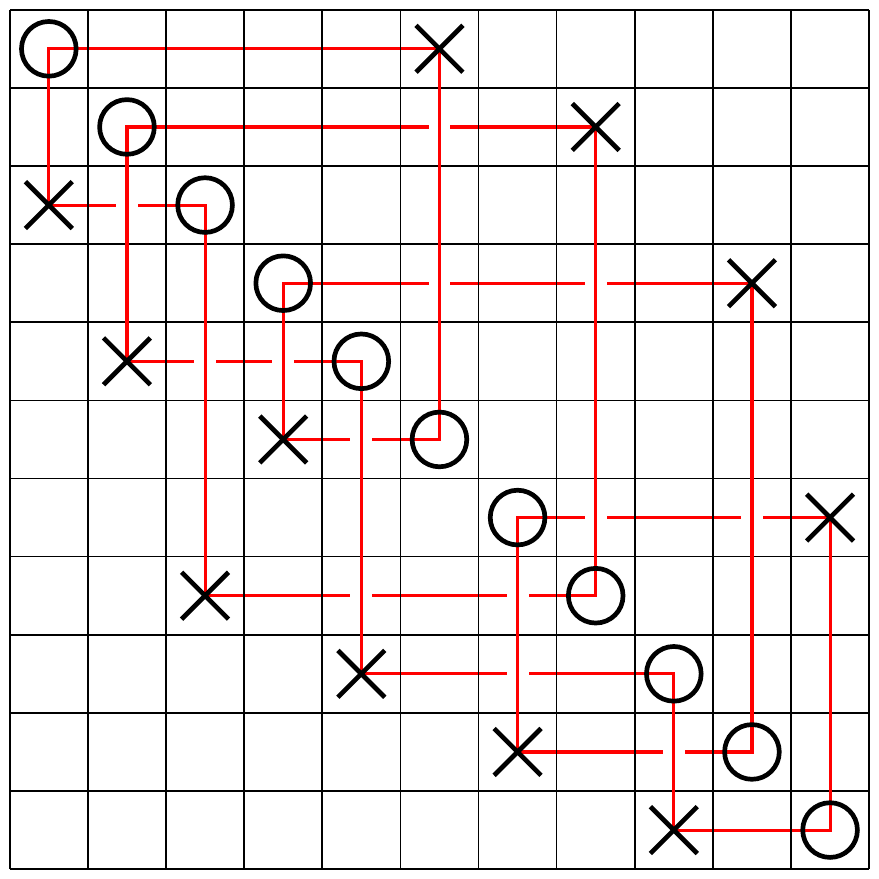}
& $13n_{1291}$ & \includegraphics[width=\linewidth]{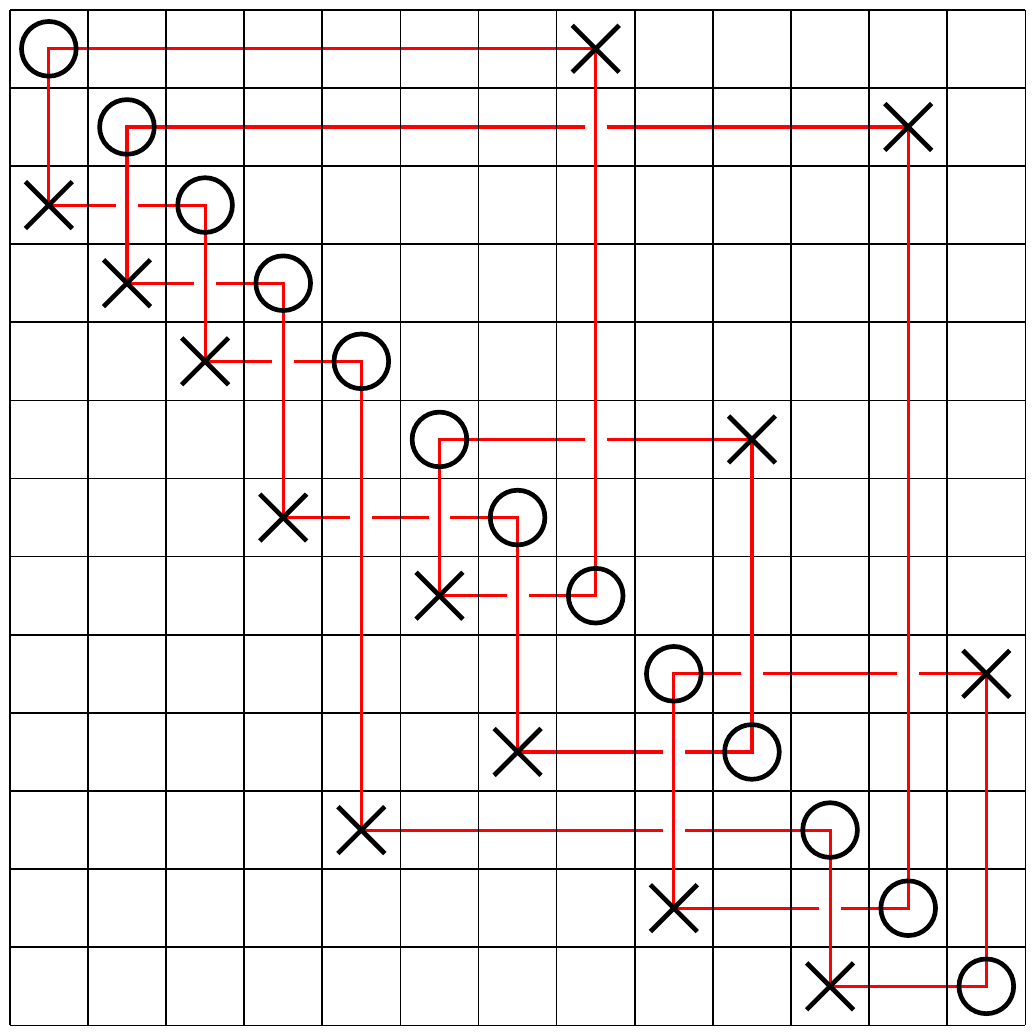} \\

$13n_{1320}$ & \includegraphics[width=\linewidth]{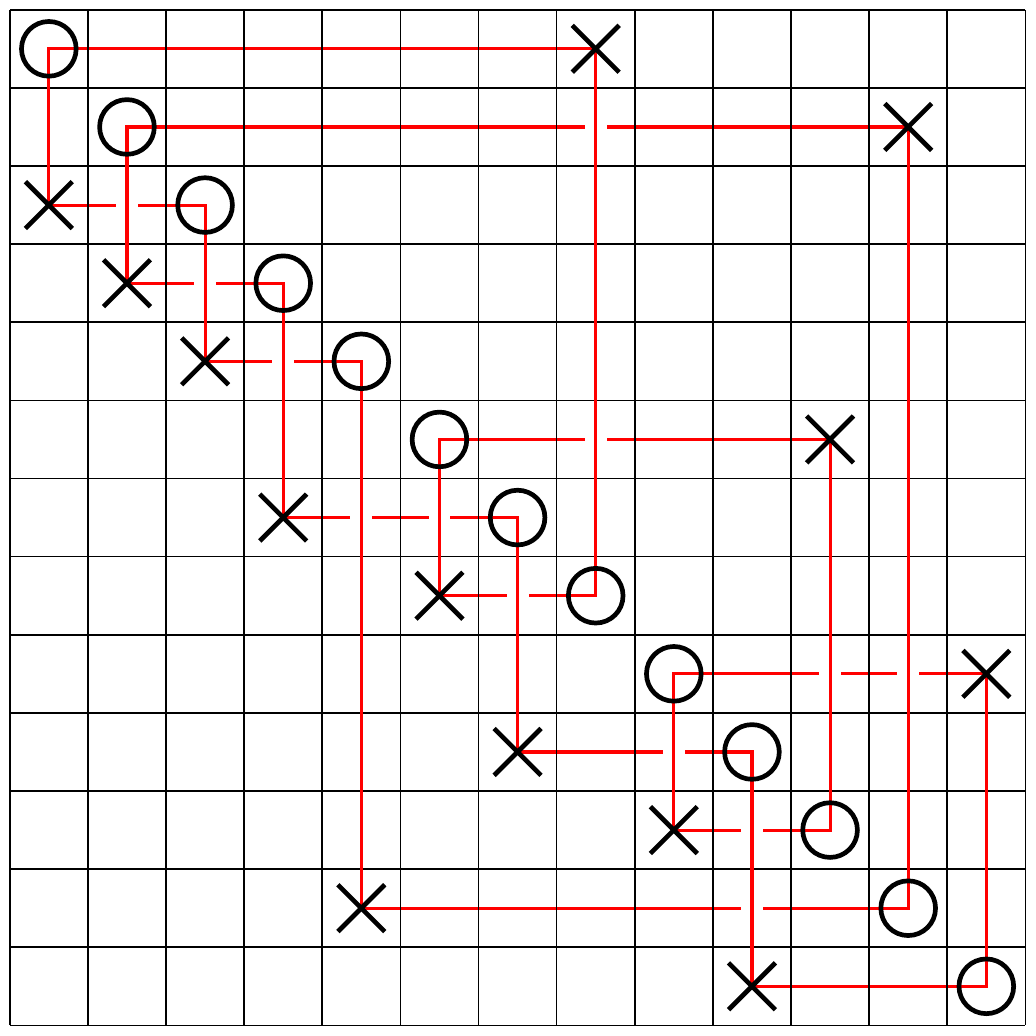}
& $13n_{2405}$ & \includegraphics[width=\linewidth]{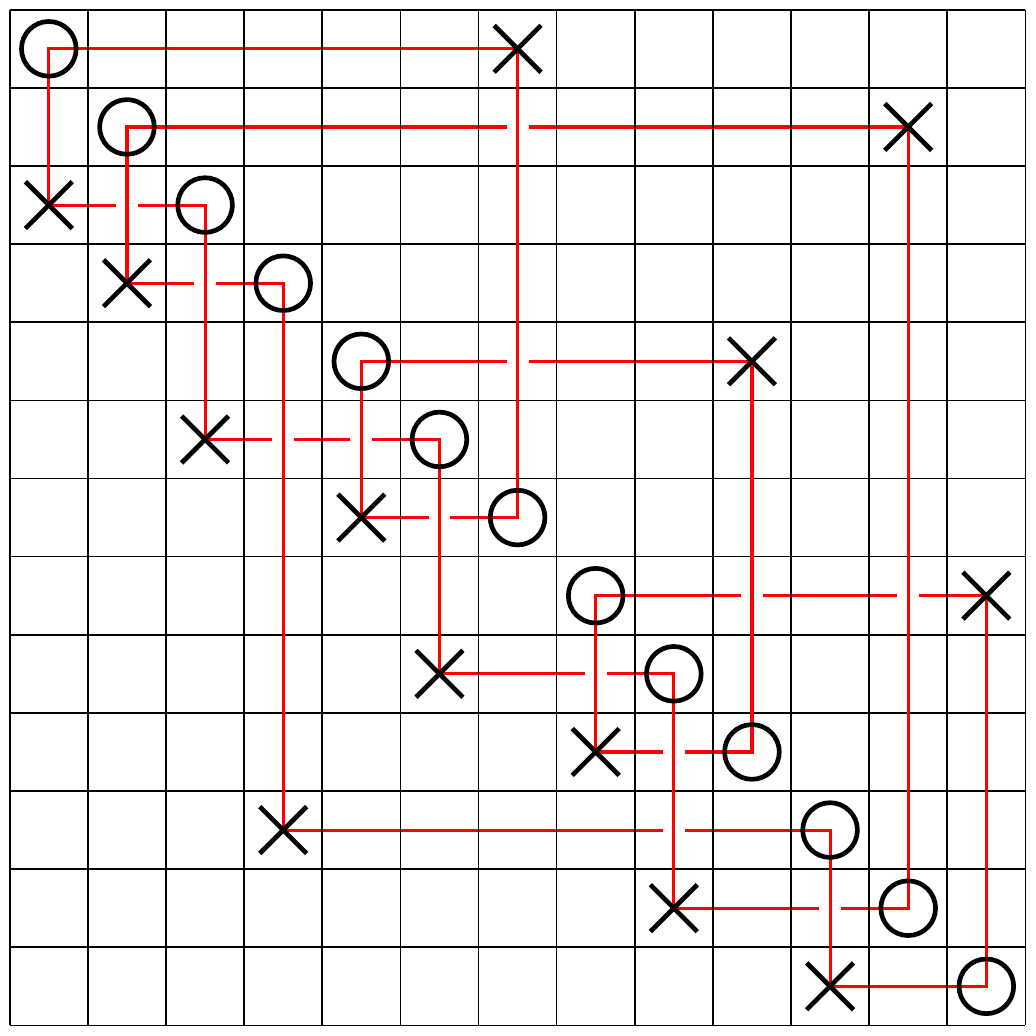} \\

$13n_{4587}$ & \includegraphics[width=\linewidth]{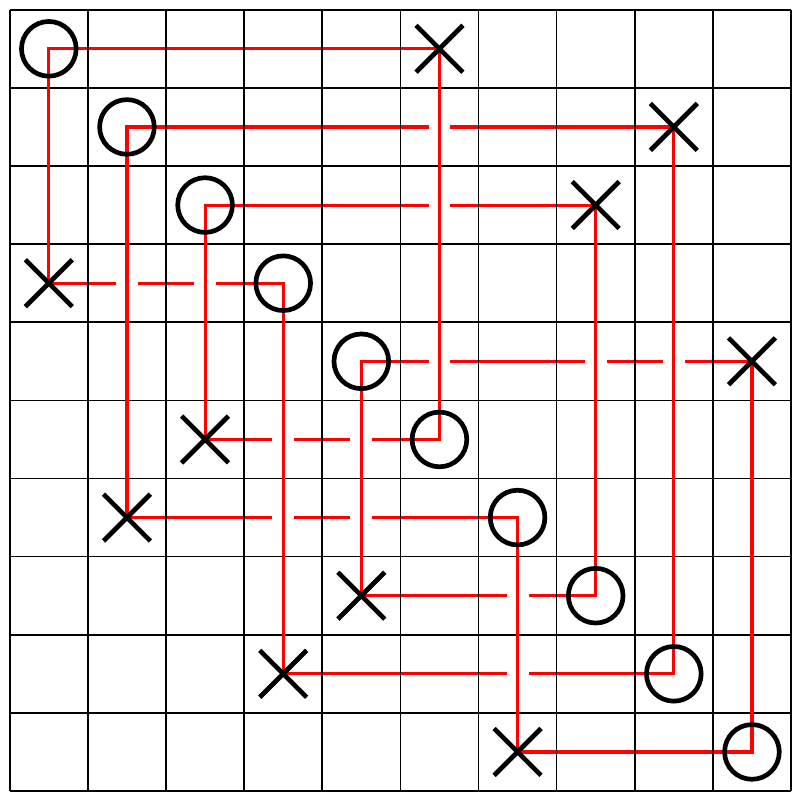}
& $14n_{5644}$ & \includegraphics[width=\linewidth]{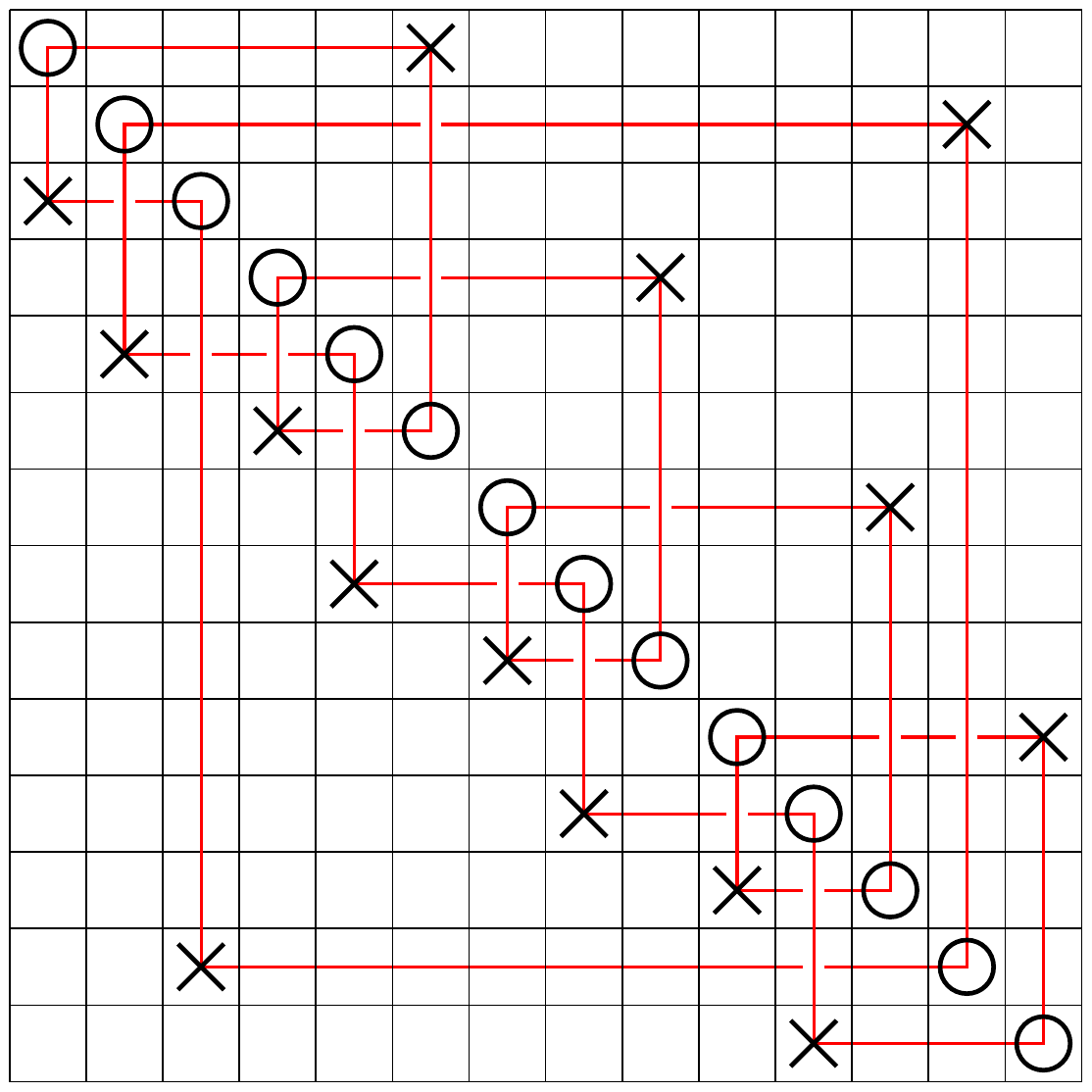} \\

\bottomrule
\end{longtable}

\bibliographystyle{alpha}
\bibliography{references}

\end{document}